\documentclass[11pt]{amsart}

\usepackage{amsmath,amssymb,latexsym,soul,cite}
\usepackage{xcolor,enumitem,graphicx}
\usepackage[colorlinks=true,urlcolor=blue,
citecolor=red,linkcolor=blue,linktocpage,pdfpagelabels,
bookmarksnumbered,bookmarksopen]{hyperref}
\usepackage[english]{babel}
\usepackage[T1]{fontenc}
\usepackage[utf8]{inputenc}
\usepackage[hyperpageref]{backref}

\usepackage[left=2.8cm,right=2.8cm,top=2.9cm,bottom=2.9cm]{geometry}

\allowdisplaybreaks
\usepackage{mathtools}
\mathtoolsset{showonlyrefs}

\numberwithin{equation}{section}

\newtheorem{thm}{Theorem}[section]

  \theoremstyle{plain}
  \newtheorem{lem}[thm]{Lemma}
  \theoremstyle{plain}
  \newtheorem{prop}[thm]{Proposition}
  \theoremstyle{plain}
  
  \theoremstyle{plain}
  \newtheorem{definition}[thm]{Definition}
    \theoremstyle{definition}
\newtheorem{rem}[thm]{Remark}

\newcommand{\R}{{\mathbb R}}
\newcommand{\N}{{\mathbb N}}

\definecolor{revisionblue}{RGB}{0,55,125}

\newcommand{\dx}{\,dx}

\title[Non-validity of the Szeg\H{o}--Weinberger inequality]{Non-validity of the Szeg\H{o}--Weinberger inequality\\ for the fractional Laplacian}

\author[V.~Bobkov]{Vladimir Bobkov}
\author[E.~Parini]{Enea Parini}

\address[V.~Bobkov]{Institute of Mathematics, Ufa Federal Research Centre, RAS,
	Chernyshevsky str. 112, 450008 Ufa, Russia} \email{bobkov@matem.anrb.ru}
\address[E. Parini]{Aix Marseille Univ, CNRS, I2M, 3 place Victor Hugo, 13331 Marseille CEDEX 3, France}
\email{enea.parini@univ-amu.fr}

\address[]{} \email{}


\thanks{E.P.~acknowledges partial support from the project ``ANR STOIQUES - Shape and Topology Optimization: Impactful QUestions and Emerging Subjects'' (ANR-24-CE40-2216) by the French National Research Agency.}

\begin{document}

\begin{abstract}
We consider the maximization problem for the first nontrivial eigenvalue $\mu_1(\Omega)$ of the fractional Neumann Laplacian over bounded Lipschitz open sets $\Omega \subset \mathbb{R}^N$ of fixed measure. 
In contrast to the local case, we prove that the supremum is not attained, implying that the fractional counterpart of the Szeg\H{o}--Weinberger inequality is not true. 
The arguments are based on deriving a first-order expansion formula for $\mu_1(\Omega \cup B_\rho(z))$ in terms of the radius $\rho>0$ of a ball $B_\rho(z)$ disjoint from $\Omega$.
By means of a decay estimate on the eigenfunctions, we then show that a suitable rescaling of $\Omega \cup B_\rho(z)$ increases $\mu_1$ when $z$ is sufficiently far from $\Omega$ and $\rho$ is sufficiently small.
\end{abstract}

\maketitle

\section{Introduction}

Let $s\in(0,1)$, and let $\Omega\subset\R^N$, $N \geq 2$, be a nonempty, bounded open set with Lipschitz boundary.
We consider the eigenvalue problem
\begin{equation}\label{eq:eigenvalueproblem}
\left\{
\begin{aligned}
(-\Delta)^s u&=\mu u  \quad \text{in }\Omega,\\
\mathcal N_s u&=0 \quad ~~\text{in }\Omega^c,
\end{aligned}
\right.
\end{equation}
where $\Omega^c := \R^N \setminus \overline{\Omega}$. Here $(-\Delta)^s$ is the fractional Laplacian, which is defined pointwise for sufficiently smooth functions by
$$
(-\Delta)^su(x)=c_{N,s}\lim_{\varepsilon\to0^+}\int_{\R^N\setminus B_\varepsilon(x)}\frac{u(x)-u(y)}{|x-y|^{N+2s}}\,dy,
$$
where $c_{N,s}>0$ is a suitable normalization constant, and $\mathcal N_s$ is the \emph{nonlocal normal derivative}, defined as
$$
\mathcal N_su(x):=c_{N,s}\int_\Omega\frac{u(x)-u(y)}{|x-y|^{N+2s}}\,dy,\quad x\in\Omega^c.
$$
The problem \eqref{eq:eigenvalueproblem} will be referred to as the \emph{Neumann eigenvalue problem} for the fractional Laplacian. This problem was first introduced in \cite{dipierrorosotonvaldinoci}, where the authors proved that it admits a discrete spectrum $\{\mu_k(\Omega)\}_{k \in \N}$ satisfying
$$
0= \mu_0(\Omega) < \mu_1(\Omega) \leq \dots \leq \mu_k(\Omega) \to \infty \quad \text{as}~ k \to \infty.
$$ 
A classical problem in spectral shape optimization consists in the minimization, or maximization, of a functional depending on the eigenvalues of a differential operator. In order to introduce the problem we are interested in, let us recall a few known results.

In the limit case $s \to 1^-$, \eqref{eq:eigenvalueproblem} becomes the classical Neumann eigenvalue problem for the Laplacian:
\begin{equation}\label{eq:eigenvalueproblemlocal}
	\left\{
	\begin{aligned}
		-\Delta u&=\mu u  \quad \text{in }\Omega,\\
		\frac{\partial u}{\partial \nu}&=0 \quad ~~\text{on }\partial \Omega,
	\end{aligned}
	\right.
\end{equation}
where $\partial u/\partial \nu$ is the normal derivative of $u$ at the boundary (see \cite{bobkovparini}). 
The well-known results of Szeg\H{o} \cite{szego} and Weinberger \cite{weinberger} state that, 
among bounded Lipschitz open sets with fixed volume, the ball maximizes the first nontrivial eigenvalue of \eqref{eq:eigenvalueproblemlocal}. 
In other words, for every such $\Omega \subset \R^N$, it holds
\begin{equation}\label{eq:SW} 
\mu_1(\Omega) \leq \mu_1(\Omega^*),
\end{equation}
where $\Omega^* \subset \R^N$ is a ball of the same volume as $\Omega$. Therefore, it would be natural to try to extend the same result to the nonlocal case \eqref{eq:eigenvalueproblem}. Nevertheless, when dealing with nonlocal shape optimization problems, unexpected phenomena can occur.

Indeed, let us consider the \emph{Dirichlet} eigenvalue problem for the fractional Laplacian 
\begin{equation}\label{eq:eigenvalueproblemdirichlet}
	\left\{
	\begin{aligned}
		(-\Delta)^s u&=\lambda u  \quad \text{in }\Omega,\\
		u&=0 \quad ~~\text{in } \R^N \setminus \Omega,
	\end{aligned}
	\right.
\end{equation}
and its local counterpart
\begin{equation}\label{eq:eigenvalueproblemdirichletlocal}
	\left\{
	\begin{aligned}
		-\Delta u&=\lambda u  \quad \text{in }\Omega,\\
		u&=0 \quad ~~\text{on }\partial \Omega.
	\end{aligned}
	\right.
\end{equation}
Both problems admit a discrete spectrum $\{\lambda_k(\Omega)\}_{k \geq 1}$ satisfying
$$
0 < \lambda_1(\Omega) \leq \lambda_2(\Omega) \leq \dots \leq \lambda_k(\Omega) \to \infty \quad \text{as}~ k \to \infty.
$$ 
As for the first eigenvalue $\lambda_1(\Omega)$, the \emph{Faber--Krahn inequality} asserts that the ball is a minimizer under a volume constraint for both problems, see \cite[Theorem~9.2~(1)]{almgrenlieb} or 
\cite[Theorem~5]{banueloslatalamendezhernandez} for the fractional case. 
In other words, for every open set $\Omega \subset \R^N$ with finite volume, it holds
\begin{equation}\label{eq:FK} 
\lambda_1(\Omega^*) \leq \lambda_1(\Omega).
\end{equation}
When dealing with the second eigenvalue $\lambda_2(\Omega)$, the situation is strikingly different. In the local case, the \emph{Hong--Krahn--Szeg\H{o} inequality} states that a disjoint union of two equal balls minimizes the second eigenvalue of the Laplacian under a volume constraint. For the nonlocal case, instead, it was proven in \cite{brascoparini} that a minimizer \emph{does not exist}, and that a minimizing sequence is given by two disjoint balls of equal volume, whose mutual distance tends to infinity.

\medskip
In this paper we prove that, in contrast to the local case, the Szeg\H{o}--Weinberger inequality \emph{does not hold true} for the Neumann eigenvalue problem for the fractional Laplacian. More precisely, we have the following result.
\begin{thm}\label{thm:nonexistence}
	Let $N \geq 2$, $s\in(0,1)$, and $m > 0$. Then, the shape optimization problem
	\begin{equation}\label{eq:maximization}
		\sup\left\{\mu_1(\Omega) \,\big|\,
		\Omega\subset\R^N\text{ is a bounded Lipschitz open set},
		|\Omega|=m
		\right\},
	\end{equation}
	where $\mu_1(\Omega)$ is the first nontrivial eigenvalue of \eqref{eq:eigenvalueproblem}, does not admit a maximizer. More precisely, for every nonempty bounded Lipschitz open set $\Omega\subset\R^N$, there exists a bounded Lipschitz open set $\widehat\Omega\subset\R^N$ such that
	$$
	|\widehat\Omega|=|\Omega|\quad\text{and}\quad\mu_1(\widehat\Omega)>\mu_1(\Omega).
	$$
	
	Moreover, if we denote by $\Theta_{s,m}$ the quantity in \eqref{eq:maximization}, then, for any admissible $\Omega$, 
	\begin{equation}\label{eq:thm11bound}
	\mu_1(\Omega) < \Theta_{s,m} \leq 
	\frac{2(N+2s)^{1+2s/N}}{N(2s)^{2s/N}} \lambda_1(\Omega^*), 
	\end{equation}
	where $\Omega^*$ is a ball of the same volume $m$ as $\Omega$. 
	In particular, $\Theta_{s,m}$ is bounded. 
\end{thm}
The idea of the proof consists in showing that, for any fixed $\Omega$, there exists 
a sufficiently small ball $B_\rho(z)$ centered sufficiently far from $\Omega$, 
such that a suitable rescaling of $\Omega \cup B_\rho(z)$ has a strictly larger eigenvalue. To this end, we make use of the following first-order expansion of the first nontrivial eigenvalue of $\Omega \cup B_\rho(z)$.

\begin{thm}\label{prop:topological}
	Let $z\in \Omega^c$ and $\rho\in(0,\mathrm{dist}(z,\Omega)/2)$.
	Then,
	$$
	\mu_1(\Omega\cup B_\rho(z))=\mu_1(\Omega)+|B_\rho(z)|\,\inf_{\substack{u\in E_1(\Omega)\\\|u\|_{L^2(\Omega)}=1}}\mathcal D_z(u)+o(|B_\rho(z)|)
	\quad\text{as }\rho\to0,
	$$
	where $E_1(\Omega)$ is the eigenspace associated to $\mu_1(\Omega)$, and
	\begin{equation}\label{eq:topologicalcoefficient}
		\mathcal D_z(u):=c_{N,s}\int_{\Omega^c}\frac{(u(z)-u(y))^2}{|z-y|^{N+2s}}\,dy-\mu_1(\Omega)u(z)^2.
	\end{equation}
\end{thm}

\medskip
The paper is organized as follows. After introducing some definitions and preliminary results in Section \ref{sec:definitions}, in Section~\ref{sec:technical} we prove a few technical lemmas, some of which might be of independent interest. 
Section~\ref{sec:topological} is devoted to the proof of Theorem~\ref{prop:topological}, while our main result, Theorem~\ref{thm:nonexistence}, is proven in Section~\ref{sec:nonexistence}. Finally, we state some open questions in Section \ref{sec:openquestions}.

\section{Definitions and preliminary results} \label{sec:definitions}

Let $N \geq 2$, and let $\Omega \subset \R^N$ be a bounded, open set with Lipschitz boundary. For $s \in (0,1)$, the standard fractional Sobolev space $H^s(\Omega)$ is defined as
$$
H^s(\Omega):=\left\{u\in L^2(\Omega)\,\bigg|\, \iint_{\Omega\times\Omega}\frac{(u(x)-u(y))^2}{|x-y|^{N+2s}}\dx\,dy<\infty\right\},
$$
endowed with the norm defined by \[\|u\|_{H^s(\Omega)}^2:=\|u\|_{L^2(\Omega)}^2+[u]^2_{H^s(\Omega)},\]
where
\[ [u]_{H^s(\Omega)}:= \left( \iint_{\Omega\times\Omega}\frac{(u(x)-u(y))^2}{|x-y|^{N+2s}}\dx\,dy\right)^{1/2}.\] 
For the variational formulation of the eigenvalue problem \eqref{eq:eigenvalueproblem}, however, a different Hilbert space is needed. Following \cite{dipierrorosotonvaldinoci}, we define the space $H^s_{\Omega,0}$ as
$$
H^s_{\Omega,0}:=\left\{u:\R^N\to\R \,\Big|\, u \text{ is measurable and } \|u\|_{L^2(\Omega)}^2+[u]^2_{\Omega,0}<\infty\right\},
$$
where
$$
[u]_{\Omega,0}:=\left(\iint_{\R^{2N}\setminus(\Omega^c)^2}\frac{(u(x)-u(y))^2}{|x-y|^{N+2s}}\dx\,dy\right)^{1/2}.
$$
Here, we recall that $\Omega^c= \R^N \setminus \overline{\Omega}$.\footnote{Since $\partial \Omega$ is Lipschitz, it is a negligible set, and hence integrating over $\R^N \setminus \Omega$ or $\R^N \setminus \overline{\Omega}$ is perfectly equivalent.} 
By definition, it is clear that any $u \in H^s_{\Omega,0}$ satisfies $u|_\Omega \in H^s(\Omega)$
and \[ [u]_{H^s(\Omega)} \leq [u]_{\Omega,0}.\]

The spectrum of the problem \eqref{eq:eigenvalueproblem} consists of a discrete nondecreasing sequence of eigenvalues
$$
0= \mu_0(\Omega) < \mu_1(\Omega) \leq \dots \leq \mu_k(\Omega) \to \infty \quad \text{as}~ k \to \infty, 
$$ 
see \cite[Theorem~3.11]{dipierrorosotonvaldinoci}. 
Moreover, each eigenspace is finite-dimensional. In particular, the first nontrivial eigenvalue $\mu_1(\Omega)$ can be characterized variationally as
\begin{equation}\label{eq:variational}
	\mu_1(\Omega)=\min\left\{\frac{c_{N,s}}2[u]^2_{\Omega,0} \,\bigg|\, u\in H^s_{\Omega,0},\ \int_\Omega u^2=1,\ \int_\Omega u=0\right\},
\end{equation}
where $c_{N,s}>0$ is an appropriate normalization constant (see, e.g., \cite[Section~3]{dinezzapalatuccivaldinoci}). Every minimizer of \eqref{eq:variational} is a weak solution of \eqref{eq:eigenvalueproblem} with $\mu=\mu_1(\Omega)$, that is,
$$
\frac{c_{N,s}}2\iint_{\R^{2N}\setminus(\Omega^c)^2}\frac{(u(x)-u(y))(v(x)-v(y))}{|x-y|^{N+2s}}\dx\,dy=\mu_1(\Omega)\int_\Omega uv
$$
for any $v\in H^s_{\Omega,0}$. 
In what follows, we denote by $E_1(\Omega)$ the eigenspace corresponding to $\mu_1(\Omega)$.

\begin{rem}
We observe that $\mu_1(\Omega)$ is always strictly positive, even when $\Omega$ is not connected. Indeed, for any $u\in H^s_{\Omega,0}$ with $\int_\Omega u=0$, one has  
$$
\begin{aligned}
	[u]^2_{\Omega,0}
	\geq 
	[u]^2_{H^s(\Omega)}
	\geq\frac{1}{\operatorname{diam}(\Omega)^{N+2s}}\int_\Omega\int_\Omega(u(x)-u(y))^2\dx\,dy =
	\frac{2|\Omega|}{\operatorname{diam}(\Omega)^{N+2s}}\int_\Omega u^2,
\end{aligned}
$$
which implies
$$
\mu_1(\Omega) \geq \frac{c_{N,s}|\Omega|}{\operatorname{diam}(\Omega)^{N+2s}}>0.
$$

For comparison, let us denote by $\mu_1^{\mathrm{loc}}(\Omega)$ the eigenvalue of the classical Neumann Laplacian in $\Omega$ given by
\begin{equation}\label{eq:muloc}
\mu_1^{\mathrm{loc}}(\Omega):=\min\left\{\int_\Omega|\nabla u|^2 \,\bigg|\, u\in H^1(\Omega),\ \int_\Omega u^2=1,\ \int_\Omega u=0\right\}.
\end{equation}
If $\Omega$ is connected, then $\mu_1^{\mathrm{loc}}(\Omega)$ is the first \textit{positive} eigenvalue, while if $\Omega$ has several connected components, then $\mu_1^{\mathrm{loc}}(\Omega)=0$.
\end{rem}

The Dirichlet eigenvalue problem \eqref{eq:eigenvalueproblemdirichlet} also admits a discrete nondecreasing sequence of eigenvalues
$$
0 < \lambda_1(\Omega) \leq \lambda_2(\Omega) \dots \leq \lambda_k(\Omega) \to \infty \quad \text{as}~ k \to \infty, 
$$ 
and the first eigenvalue $\lambda_1(\Omega)$ can be characterized variationally as (see, e.g., \cite{brascoparini})
\begin{equation}\label{eq:variationaldirichlet}
	\lambda_1(\Omega)=\min\left\{\frac{c_{N,s}}2[u]^2_{H^s(\R^N)} \,\bigg|\, u\in H^s_0(\Omega),\, \int_\Omega u^2=1\right\},
\end{equation}
where $H^s_0(\Omega)$ is defined as the closure of $\mathcal{C}^\infty_c(\Omega)$ with respect to the seminorm $[\cdot]_{H^s(\R^N)}$. 

A crucial notion which will be used several times in the present work is the \emph{$s$-minimal extension} of a function $u \in H^s(\Omega)$.
\begin{definition}
Let $u\in H^s(\Omega)$. The \emph{$s$-minimal extension} of $u$ is a function $\widetilde u: \mathbb{R}^N \to \mathbb{R}$ which coincides with $u$ in $\Omega$, and which satisfies
\begin{equation}\label{eq:minimalextension}
	\widetilde u(x)=\frac{\displaystyle\int_\Omega\frac{u(y)}{|x-y|^{N+2s}}\,dy}{\displaystyle\int_\Omega\frac{1}{|x-y|^{N+2s}}\,dy}
\end{equation}
for every $x \in \Omega^c$.
\end{definition}

We observe that \eqref{eq:minimalextension} is equivalent to the condition $\mathcal N_s\widetilde u=0$ in $\Omega^c$. 
By \cite[Theorem~2.8]{mugnaiproiettilippi}, any eigenfunction $\varphi$ of \eqref{eq:eigenvalueproblem} satisfies $\mathcal N_s \varphi = 0$ a.e.\ in $\Omega^c$. 
In what follows, we always identify $\varphi$ with its representative satisfying $\mathcal N_s \varphi = 0$ \textit{everywhere} in $\Omega^c$. 
Consequently, $\varphi$ coincides with the $s$-minimal extension of $\varphi|_\Omega$ in $\Omega^c$. 
Note also that any $\varphi$ is bounded in $\R^N$, see \cite[Proposition~3.4]{mugnaiproiettilippi}.
Hence, since the first eigenspace $E_1(\Omega)$ is finite dimensional, the first eigenfunctions are uniformly bounded on bounded subsets of $E_1(\Omega)$.

By \cite[Proposition~2.2, Remark~2.3]{bobkovparini}, 
the $s$-minimal extension $\widetilde u$ of a given function $u \in H^s(\Omega)$, 
belongs to $H^s_{\Omega,0}$, and is such that 
\begin{equation}\label{eq:smin} 
[\widetilde u]^2_{\Omega,0} = \min \left\{ [v]^2_{\Omega,0}\,\bigg|\,v \in H^s_{\Omega,0},\,v \equiv u \text{ in }\Omega \right\}.
\end{equation}

\section{Technical lemmas} \label{sec:technical}

In the following, we will prove several technical lemmas, which will provide the estimates needed for Theorem~\ref{prop:topological}. Throughout the rest of the work, for a fixed $z\in \Omega^c = \R^N \setminus \overline{\Omega}$ and $\rho\in(0,\mathrm{dist}(z,\Omega)/2)$, we will write $B_\rho:=B_\rho(z)$ and $\Omega_\rho:=\Omega\cup B_\rho$.

For any open set $D\supset\Omega$, with $D^c:=\R^N\setminus\overline D$, we have the disjoint decomposition
\begin{equation}\label{eq:domain-decomposition}
	\R^{2N}\setminus(D^c)^2
	=\left(\R^{2N}\setminus(\Omega^c)^2\right)
	\cup\left((\Omega^c)^2\setminus(D^c)^2\right).
\end{equation}
Consequently, splitting the integral defining the $H_{D,0}^s$-seminorm, we get, for any measurable function $f:\R^N\to\R$,
\begin{equation}\label{eq:seminorm-decomposition}
	[f]^2_{D,0}
	=[f]^2_{\Omega,0}
	+\iint_{(\Omega^c)^2\setminus(D^c)^2}\frac{(f(x)-f(y))^2}{|x-y|^{N+2s}}\dx\,dy.
\end{equation}

The purpose of the following two lemmas is to establish local $L^2$-bounds and exterior regularity estimates for $s$-minimal extensions.

\begin{lem} \label{lem:extensionHs}
Let $U \subset  \subset \Omega^c$ be an open, bounded set.
Then, there exists $C_{U}> 0$ such that
$$ 
\|\widetilde{u}\|_{L^2(U)} \leq C_{U} \|u\|_{H^s(\Omega)}
\quad \text{for any}~ u \in H^s(\Omega). 
$$
\end{lem}
\begin{proof}
Since $\Omega$ has a Lipschitz boundary, there exists a bounded extension operator $E: H^s(\Omega) \to H^s(\R^N)$, see, e.g., \cite[Theorem~5.4]{dinezzapalatuccivaldinoci}.
Denote its operator norm by $C_E$.
Let $u \in H^s(\Omega)$.
By H\"{o}lder's inequality, for almost every $x\in U$ we have
$$ 
\bigg( \int_\Omega \frac{u(y)-Eu(x)}{|x-y|^{N+2s}}\,dy\bigg)^2 \leq \left(\int_\Omega \frac{1}{|x-y|^{N+2s}}\,dy \right)\left(\int_\Omega \frac{(u(y)-Eu(x))^2}{|x-y|^{N+2s}}\,dy \right).
$$
In view of \eqref{eq:minimalextension}, this implies
$$ \left(\int_\Omega \frac{1}{|x-y|^{N+2s}}\,dy \right) (\widetilde{u}(x) - Eu(x))^2 \leq \int_\Omega \frac{(u(y)-Eu(x))^2}{|x-y|^{N+2s}}\,dy .$$
Since $\Omega$ and $U$ are bounded, we can choose $R>0$ such that $\Omega\cup U\subset B_R(0)$.
For any $x \in U$ and $y\in\Omega$, we have $|x-y| \leq 2R$, and hence
$$
\int_\Omega\frac{1}{|x-y|^{N+2s}}\,dy\geq\frac{|\Omega|}{(2R)^{N+2s}}.
$$
Consequently,
$$ (\widetilde{u}(x) - Eu(x))^2  \leq C \int_\Omega \frac{(u(y)-Eu(x))^2}{|x-y|^{N+2s}}\,dy ,$$
where $C:=(2R)^{N+2s}/|\Omega|$.
Integrating over $U$, we get
$$\int_U (\widetilde{u} - Eu)^2  \leq C \int_U \int_\Omega \frac{(u(y)-Eu(x))^2}{|x-y|^{N+2s}}\,{dy\dx} \leq C\|Eu\|_{H^s(\R^N)}^2. 
$$
Finally, using the algebraic inequality $a^2 \leq 2(a-b)^2 + 2b^2$, we obtain
\begin{align}
\int_U \widetilde{u}^2  
&\leq 2\int_U (\widetilde{u} - Eu)^2+ 2\int_U (Eu)^2 \leq 2(C+1)\|Eu\|_{H^s(\R^N)}^2, 
\end{align}
which yields the inequality
$$ 
\|\widetilde{u}\|_{L^2(U)} \leq C_{U} \|u\|_{H^s(\Omega)},
$$
where $C_{U}>0$ depends on $\Omega$ and $U$.
\end{proof}

\begin{lem} \label{lem:C1estimate}
Let $U \subset \subset \Omega^c$ be an open, bounded set.
Then, there exists $C_{U} > 0$ such that, for every $u \in H^s(\Omega)$, $\widetilde{u} \in \mathcal{C}^1(U)$ and 
\begin{equation}\label{eq:C1estimate}
\|\widetilde{u}\|_{\mathcal{C}^1(U)}^2 + \sup_{x \in U} \int_{\Omega^c} \frac{(\widetilde{u}(x)-\widetilde{u}(y))^2}{|x-y|^{N+2s}}\,dy \leq C_{U} \|u\|_{H^s(\Omega)}^2.
\end{equation}
As a consequence, if $\partial U$ has zero measure, and $V$ is an open set such that $U\subset V\subset\subset \Omega^c$, then
\begin{equation} \label{eq:lemmaestimatedifference}
	 0 \leq \frac{1}{2} \left([\widetilde{u}]^2_{\Omega \cup U,0} - [\widetilde{u}]^2_{\Omega,0}\right) \leq  C_{V} |U| \| u\|_{H^s(\Omega)}^2.
\end{equation}
\end{lem}
\begin{proof}
Let $\delta:=\operatorname{dist}(\Omega,U)>0$, and choose $R>0$ such that $\overline\Omega\cup\overline U\subset B_{R/2}(0)$.
For brevity, we denote 
$$
N(x):=\int_\Omega\frac{u(y)}{|x-y|^{N+2s}}\,dy\quad\text{and}\quad D(x):=\int_\Omega\frac{1}{|x-y|^{N+2s}}\,dy,
$$
so that $\widetilde{u}(x) = N(x)/D(x)$ in $\Omega^c$ by \eqref{eq:minimalextension}. 
For any $x\in U$ and $y\in\Omega$, we have
$$
|\nabla_x(|x-y|^{-N-2s})|
=
(N+2s)|x-y|^{-N-2s-1}
\leq
(N+2s)\delta^{-N-2s-1}.
$$
Hence, recalling that $u\in L^1(\Omega)$, Lebesgue's dominated convergence theorem ensures that $N, D \in \mathcal{C}^1(U)$.
Moreover, for any $x\in U$, we have
$$
|N(x)|+|\nabla N(x)|\leq |\Omega|^{1/2}\delta^{-N-2s}\left(1+\frac{N+2s}{\delta}\right)\|u\|_{L^2(\Omega)},
$$
$$
D(x)\geq R^{-N-2s}|\Omega|
\quad\text{and}\quad
|\nabla D(x)|\leq(N+2s)|\Omega|\delta^{-N-2s-1}.
$$
Therefore, \eqref{eq:minimalextension} implies that $\widetilde u \in \mathcal{C}^1(U)$ and that
\begin{equation}\label{eq:C1estimateextension}
\|\widetilde u\|_{\mathcal{C}^1(U)}=\|\widetilde u\|_{L^\infty(U)}+\|\nabla\widetilde u\|_{L^\infty(U)}\leq C_U\|u\|_{L^2(\Omega)},
\end{equation}
for some $C_U>0$ independent of $u$.
This establishes the required inequality for the first term on the left-hand side of \eqref{eq:C1estimate}.

Let us now consider the second term on the left-hand side of \eqref{eq:C1estimate}. We will estimate it over three subsets of $\Omega^c$.
First, we note that the same estimate as \eqref{eq:C1estimateextension} holds for the set $U' := \bigcup_{x\in U}B_{\delta/2}(x)$, since this set is bounded and its distance to $\Omega$ is at least $\delta/2$.
In particular, the segment joining $x\in U$ to $y\in B_{\delta/2}(x)$ lies in $U'$, and hence 
$$
|\widetilde u(x)-\widetilde u(y)| \leq \|\nabla \widetilde{u}\|_{L^\infty(U')} |x-y|
\leq 
C_{U'}\|u\|_{L^2(\Omega)} |x-y|,
$$
which yields
\begin{equation}\label{eq:lem22:0}
\int_{B_{\delta/2}(x)}\frac{(\widetilde u(x)-\widetilde u(y))^2}{|x-y|^{N+2s}}\,dy\leq C_{U'}^2 \|u\|_{L^2(\Omega)}^2
\int_{B_{\delta/2}(x)}\frac{1}{|x-y|^{N+2s-2}}\,dy
=:
C_1 \|u\|_{L^2(\Omega)}^2,
\end{equation}
with $C_1 >0$ depending on $U$. Notice that the last integral is convergent since $N+2s-2 < N$ for $s \in (0,1)$. 

For $y\in\Omega^c\setminus B_R(0)$ and $\xi\in\Omega \subset B_{R/2}(0)$, we have $|\xi| \leq |y|/2$, so that \[\frac{1}{2}|y| \leq |\xi-y| \leq 2|y|.\] 
Thus, for such $y$, \eqref{eq:minimalextension} gives 
\begin{equation} \label{eq:4N+2s}
|\widetilde u(y)| \leq \frac{4^{N+2s}}
{|\Omega|} \displaystyle\int_\Omega |u(\xi)|\,d\xi\leq \frac{4^{N+2s}}{|\Omega|^{1/2}}\|u\|_{L^2(\Omega)}.
\end{equation}
We then derive, for every $x \in U$, 
\begin{align} 
\int_{\Omega^c\setminus B_R(0)} 
&\frac{(\widetilde{u}(x)-\widetilde{u}(y))^2}{|x-y|^{N+2s}}\,dy 
\leq 2 \, \widetilde{u}(x)^2 \int_{\Omega^c\setminus B_R(0)} \frac{1}{|x-y|^{N+2s}}\,dy + 2\int_{\Omega^c \setminus B_R(0)} \frac{\widetilde{u}(y)^2}{|x-y|^{N+2s}}\,dy  \end{align}
and hence, by \eqref{eq:C1estimateextension} and \eqref{eq:4N+2s}, 
\begin{equation} \label{eq:claudeC2} \int_{\Omega^c\setminus B_R(0)} 
\frac{(\widetilde{u}(x)-\widetilde{u}(y))^2}{|x-y|^{N+2s}}\,dy  \leq C_2  \|u\|_{L^2(\Omega)}^2,\end{equation}
where $C_2>0$ depends on $U$.

To estimate the required integral over the remaining bounded region $(\Omega^c\cap B_R(0))\setminus B_{\delta/2}(x)$, fix a bounded extension operator $E:H^s(\Omega)\to H^s(\R^N)$, see, e.g., \cite[Theorem~5.4]{dinezzapalatuccivaldinoci}.
Denote its operator norm by $C_E$.
The minimizing property \eqref{eq:smin} of the $s$-minimal extension $\widetilde u$ gives
$$
[\widetilde u]_{\Omega,0}
\leq
[Eu]_{\Omega,0}
\leq
[Eu]_{H^s(\R^N)}
\leq 
C_E\|u\|_{H^s(\Omega)}.
$$
Integrating \[\widetilde u(y)^2\leq2 (\widetilde u(y)-u(\xi))^2+2 u(\xi)^2\] over $\xi\in\Omega$ and $y\in\Omega^c\cap B_R(0)$, and using $|y-\xi|\leq2R$, we obtain
\begin{align}
|\Omega| \int_{\Omega^c\cap B_R(0)}\widetilde u(y)^2\,dy
&\leq 
2 (2R)^{N+2s}\int_\Omega \int_{\Omega^c\cap B_R(0)} \frac{(\widetilde u(y)-u(\xi))^2}{|y-\xi|^{N+2s}}\,dy d\xi
+
2 |B_R(0)| \, \|u\|_{L^2(\Omega)}^2
\\
\label{eq:lem22:2}
&\leq
(2R)^{N+2s}[\widetilde u]^2_{\Omega,0}+2|B_R(0)|\,\|u\|_{L^2(\Omega)}^2\leq C_3\|u\|_{H^s(\Omega)}^2,
\end{align}
where
$$
C_3:=(2R)^{N+2s}C_E^2+2|B_R(0)|.
$$
Since $|x-y|\geq\delta/2$ for $x \in U$ and $y\in(\Omega^c\cap B_R(0))\setminus B_{\delta/2}(x)$, it follows from \eqref{eq:C1estimateextension} and \eqref{eq:lem22:2} that
\begin{equation} \label{eq:claudeC3}
\int_{(\Omega^c\cap B_R(0))\setminus B_{\delta/2}(x)}\frac{(\widetilde u(x)-\widetilde u(y))^2}{|x-y|^{N+2s}}\,dy \leq
C_4\|u\|_{H^s(\Omega)}^2,
\end{equation}
where $C_4 > 0$ depends on $U$.
Combining now \eqref{eq:C1estimateextension} with \eqref{eq:lem22:0}, \eqref{eq:claudeC2}, and \eqref{eq:claudeC3}, we establish the estimate \eqref{eq:C1estimate}.

Finally, take $D=\Omega\cup U$ in \eqref{eq:seminorm-decomposition}.
Since $D^c=\Omega^c\setminus\overline U$ and $\partial U$ has zero measure, the added integration region $(\Omega^c)^2\setminus(D^c)^2$ equals $(U\times\Omega^c)\cup(\Omega^c\times U)$ up to a set of measure zero.
These two product sets intersect in $U\times U$, so the symmetry of the integrand gives
$$
{}[\widetilde u]^2_{\Omega\cup U,0}
=[\widetilde u]^2_{\Omega,0}+2\int_U\int_{\Omega^c}\frac{(\widetilde u(x)-\widetilde u(y))^2}{|x-y|^{N+2s}}\,dy\dx-\int_U\int_U\frac{(\widetilde u(x)-\widetilde u(y))^2}{|x-y|^{N+2s}}\,dy\dx.
$$
The inequality \eqref{eq:C1estimate} applied on $V$ and integrated over $U$ shows that the right-hand side is finite and yields \eqref{eq:lemmaestimatedifference}.
\end{proof}

The next three lemmas control the $L^2$-norms on the added ball $B_\rho$, the change in the squared $H_{\Omega_\rho,0}^s$-seminorm, and the corresponding mixed terms.

\begin{lem} \label{lem:L2estimatezeroinomega}
Let $z\in\Omega^c$.
Then, there exist $\rho_0 > 0$ and $C_0>0$ such that, for all $\rho \in (0,\rho_0)$, and for every $v \in H^s_{\Omega_\rho,0}$ satisfying $v \equiv 0$ in $\Omega$, it holds
	$$ \int_{B_\rho} v^2 \leq C_0  \rho^{\frac{2sN}{N+2s}}  [v]^2_{\Omega_\rho,0}.$$
\end{lem}
\begin{proof}
	Let $r>\rho$ be such that
	$$ A_{r,\rho} := B_r \setminus \overline{B_\rho} \subset \Omega_\rho^c.$$
	Integrating the inequality $v(x)^2 \leq 2 (v(x)-v(y))^2 + 2 v(y)^2$ for $x \in B_{\rho}$ and $y \in A_{r,\rho}$, noting that $|x-y| \leq |x-z|+|z-y| \leq \rho+r \leq 2r$, 
	and then dividing by $|A_{r,\rho}|$, 
	we obtain
	\begin{equation}\label{eq:lem23:1} 
	\int_{B_\rho} v(x)^2\dx 
	\leq 
	\frac{2(2r)^{N+2s}}{|A_{r,\rho}|} \int_{B_\rho} \int_{A_{r,\rho}} \frac{(v(x)-v(y))^2}{|x-y|^{N+2s}}\,dy\,dx 
	+ 
	\frac{2|B_1| \rho^N}{|A_{r,\rho}|} \int_{A_{r,\rho}} v(y)^2\,dy.
	\end{equation}
	Let us now equate the exponents of the two terms on the right-hand side of \eqref{eq:lem23:1}. 
	To this end, we assume that $r = \rho^{\frac{N}{N+2s}}$.
With this choice, for $\rho \in (0,1)$ sufficiently small, we get $A_{r,\rho} \subset \Omega_\rho^c$.
Moreover, since $\rho/r\to0$ as $\rho \to 0$, we have
$$
|A_{r,\rho}|=|B_1|(r^N-\rho^N)\geq\frac{|B_1|}{2}r^N=\frac{|B_1|}{2}\rho^{\frac{N^2}{N+2s}},
$$
provided $\rho$ is small enough. 
Hence, the first term on the right-hand side of \eqref{eq:lem23:1} can be estimated as
	\begin{equation}\label{eq:lem23:2}
	\frac{2(2r)^{N+2s}}{|A_{r,\rho}|} \int_{B_\rho} \int_{A_{r,\rho}} \frac{(v(x)-v(y))^2}{|x-y|^{N+2s}}\,dy\,dx  \leq \frac{2^{N+2s+2}}{|B_1|}\rho^{\frac{2sN}{N+2s}} [v]^2_{\Omega_\rho,0}.
	\end{equation}
	Let us now consider the second term.
	Take $R>0$ such that $\Omega \subset B_R$, and hence $|x-y| \leq R+r \leq 2R$ for $x \in \Omega$ and $y \in A_{r,\rho}$, whenever $\rho>0$ is small enough. 
	Recalling that $v \equiv 0$ in $\Omega$, we obtain
	\begin{align} 
	[v]^2_{\Omega_\rho,0}  \geq [v]^2_{\Omega,0} & = 2\int_{\Omega^c} \left(\int_{\Omega}\frac{1}{|x-y|^{N+2s}}\dx\right)v(y)^2\,dy\\ 
	\label{eq:lem23:3}
	& \geq  2 \int_{A_{r,\rho}} \left(\int_{\Omega}\frac{1}{|x-y|^{N+2s}}\dx\right)v(y)^2\,dy \geq \frac{2|\Omega|}{(2R)^{N+2s}} \int_{A_{r,\rho}}v^2.
	\end{align}
	Substituting \eqref{eq:lem23:2} and \eqref{eq:lem23:3} into \eqref{eq:lem23:1}, we arrive at 
	$$ \int_{B_\rho} v^2
	\leq 
	\left(\frac{2^{N+2s+2}}{|B_1|} + \frac{2(2R)^{N+2s}}{|\Omega|}  \right)  
	\rho^{\frac{2sN}{N+2s}}  [v]^2_{\Omega_\rho,0}$$
	for every $\rho>0$ sufficiently small.
\end{proof}

\begin{lem} \label{lem:estimatesforlowerbound}
Let $F$ be a finite-dimensional subspace of $H^s(\Omega)$ such that the $s$-minimal extensions of elements of bounded subsets of $F$ are uniformly bounded in $L^\infty(\R^N)$.
Let $z \in \Omega^c$.
Then, as $\rho\to0$, the following expansions hold uniformly on bounded subsets of $F$:
\begin{equation} \label{eq:estimateforlowerbound1} \frac{1}{2}\left([\widetilde u]_{\Omega_\rho,0}^2 - [\widetilde u]_{\Omega,0}^2\right) = |B_\rho| \int_{\Omega^c} \frac{(\widetilde u(z)- \widetilde u(y))^2}{|z-y|^{N+2s}}\,dy + o\left(|B_\rho|\right),
\end{equation}
and
\begin{equation} \label{eq:estimateforlowerbound2} \int_{B_\rho} \widetilde u^2 = |B_\rho| \, \widetilde u(z)^2 + o\left( |B_\rho|\right).\end{equation}
\end{lem}
\begin{proof}
Throughout the proof, we identify each element of $F$ with its $s$-minimal extension.
Let $G$ be a bounded subset of $F$.
By our assumptions, there exists a constant $M>0$ such that
\begin{equation}\label{eq:lem24:bounds}
\|u\|_{H^s(\Omega)}\leq M
\quad\text{and}\quad
\|u\|_{L^\infty(\R^N)}\leq M,
\quad\text{for any }u\in G.
\end{equation}
Fix $\eta_0\in(0,\operatorname{dist}(z,\Omega)/2)$.
By Lemma~\ref{lem:C1estimate}, there exists $C>0$ depending on $\eta_0$, such that
\begin{equation}\label{eq:lem24:gradient}
\|\nabla u\|_{L^\infty(B_{2\eta_0})}
\leq C, 
\quad\text{for any }u\in G.
\end{equation}
Set $E_r:=\Omega^c\setminus B_r$ for $r>0$.
Observe that, up to sets of measure zero,
\begin{equation}\label{eq:decomp0om} (\Omega^c)^2\setminus(\Omega_\rho^c)^2 = (B_\rho \times B_\rho) \cup (B_\rho \times E_\rho) \cup (E_\rho \times B_\rho),
\end{equation}
all the sets being mutually disjoint.
Using this partition in \eqref{eq:seminorm-decomposition} with $D=\Omega_\rho$, symmetry of the integrand, and Tonelli's theorem, we obtain
$$
\frac12\left([u]^2_{\Omega_\rho,0}-[u]^2_{\Omega,0}\right)
=\int_{B_\rho}\int_{E_\rho}\frac{(u(x)-u(y))^2}{|x-y|^{N+2s}}\,dy\dx
+\frac12\iint_{B_\rho\times B_\rho}\frac{(u(x)-u(y))^2}{|x-y|^{N+2s}}\dx\,dy.
$$
Let $u\in G$.
We first consider the integral over $B_\rho\times E_\rho$.
Let $\eta \in (0,\eta_0)$ and $\rho \in (0,\eta/2)$.
For $x\in B_\rho$ and $y\in B_\eta$, the segment joining $x$ to $y$ lies in $B_{2\eta_0}$, and $|x-y|\leq2\eta$.
Thus, the mean value theorem and integration in polar coordinates give
\begin{align}
\int_{B_\eta}\frac{(u(x)-u(y))^2}{|x-y|^{N+2s}}\,dy
&\leq \|\nabla u\|_{L^\infty(B_{2\eta_0})}^2\int_{B_{2\eta}(x)}|x-y|^{2-N-2s}\,dy\notag\\
&=\|\nabla u\|_{L^\infty(B_{2\eta_0})}^2|\partial B_1(0)|\int_0^{2\eta}h^{1-2s}\,dh
\leq C_{1}\eta^{2-2s},\label{eq:lem24:near}
\end{align}
where $C_1>0$ depends on $\eta_0$.

Let us now estimate the difference of the integrands for $x\in B_\rho$ and $y\in E_\eta$.
For any $\xi$ on the segment joining $z$ to $x$, we have
\begin{equation}\label{eq:lem24:distance}
|\xi-y|\geq|z-y|-|\xi-z|\geq|z-y|-\rho\geq\frac12|z-y|.
\end{equation}
Applying the mean value theorem to the kernel, we obtain
$$
\left|\frac1{|x-y|^{N+2s}}-\frac1{|z-y|^{N+2s}}\right|
\leq (N+2s)\rho\sup_{\xi\in[z,x]}|\xi-y|^{-N-2s-1}
\leq\frac{2^{N+2s+1}(N+2s)\rho}{|z-y|^{N+2s+1}}.
$$
On the other hand, by the $L^\infty$-bound in \eqref{eq:lem24:bounds} and \eqref{eq:lem24:gradient}, we have
$$
\left|(u(x)-u(y))^2-(u(z)-u(y))^2\right|
=|u(x)-u(z)|\,|u(x)+u(z)-2u(y)|
\leq C_2 \rho,
$$
where $C_2 > 0$. Using these two estimates together with $(u(z)-u(y))^2\leq4M^2$ and \eqref{eq:lem24:distance} applied with $\xi=x$, we deduce
$$
\begin{aligned}
\left|\frac{(u(x)-u(y))^2}{|x-y|^{N+2s}}-\frac{(u(z)-u(y))^2}{|z-y|^{N+2s}}\right|
&\leq\frac{C_3 \rho}{|z-y|^{N+2s}}
+\frac{C_4 \rho}{|z-y|^{N+2s+1}}
\end{aligned}
$$
for some $C_3$, $C_4 > 0$. Integrating over $E_\eta$, and taking into account that $E_\eta \subset \R^N\setminus B_\eta$, we obtain
\begin{equation}\label{eq:lem24:far}
\begin{aligned}
&\int_{E_\eta}\left|\frac{(u(x)-u(y))^2}{|x-y|^{N+2s}}-\frac{(u(z)-u(y))^2}{|z-y|^{N+2s}}\right|\,dy\\
&\leq |\partial B_1(0)|\rho\left(
C_3 \int_\eta^{+\infty}h^{-1-2s}\,dh
+C_4 \int_\eta^{+\infty}h^{-2-2s}\,dh\right) =C_{5}(\eta)\rho,
\end{aligned}
\end{equation}
where $C_5(\eta) > 0$ is independent of $u$, $x$, and $\rho$.

Since $B_\rho\subset B_\eta\subset\Omega^c$, we have $E_\rho=(B_\eta\setminus B_\rho)\cup E_\eta$.
Recalling that $\Omega^c=B_\eta\cup E_\eta$, and combining \eqref{eq:lem24:near} for $x$ and $z$ with \eqref{eq:lem24:far}, we obtain
$$
\sup_{\substack{u\in G\\x\in B_\rho}}\left|\int_{E_\rho}\frac{(u(x)-u(y))^2}{|x-y|^{N+2s}}\,dy-\int_{\Omega^c}\frac{(u(z)-u(y))^2}{|z-y|^{N+2s}}\,dy\right|
\leq2C_{1}\eta^{2-2s}+C_{5}(\eta)\rho.
$$
Finally, averaging over $x\in B_\rho$, first letting $\rho\to0$ for a fixed $\eta$, and then letting $\eta\to0$, we obtain
$$
\frac1{|B_\rho|}\int_{B_\rho}\int_{E_\rho}\frac{(u(x)-u(y))^2}{|x-y|^{N+2s}}\,dy\dx\longrightarrow\int_{\Omega^c}\frac{(u(z)-u(y))^2}{|z-y|^{N+2s}}\,dy
$$
uniformly with respect to $u\in G$.
This gives the first term on the right-hand side of \eqref{eq:estimateforlowerbound1}.

As for the integral over $B_\rho\times B_\rho$, the bound \eqref{eq:lem24:gradient} and the inclusion $B_\rho\subset B_{2\rho}(x)$ for $x\in B_\rho$ give
$$
\begin{aligned}
\iint_{B_\rho\times B_\rho}\frac{(u(x)-u(y))^2}{|x-y|^{N+2s}}\dx\,dy
&\leq C^2\int_{B_\rho}\int_{B_{2\rho}(x)}|x-y|^{2-N-2s}\,dy\dx\\
&= C_6 \rho^{2-2s}|B_\rho|=o(|B_\rho|),
\end{aligned}
$$
with $C_6>0$, which makes the estimate uniform with respect to $u\in G$.
This gives the second term on the right-hand side of \eqref{eq:estimateforlowerbound1}.

Finally, using $|u(x)-u(z)|\leq C \rho$ for $x\in B_\rho$ (see \eqref{eq:lem24:gradient}) and $|u(x)+u(z)|\leq2M$ (see \eqref{eq:lem24:bounds}), we get
$$
\begin{aligned}
\left|\int_{B_\rho}u(x)^2\dx-|B_\rho|\,u(z)^2\right|
&\leq\int_{B_\rho}|u(x)-u(z)|\,|u(x)+u(z)|\dx\\
&\leq2MC \rho|B_\rho|,
\quad\text{for any }u\in G,
\end{aligned}
$$
which proves \eqref{eq:estimateforlowerbound2} uniformly on $G$.
\end{proof}

\begin{lem} \label{lem:finitedimensional}
Let $F$ be a finite-dimensional subspace of $H^s(\Omega)$ such that the $s$-minimal extensions of elements of bounded subsets of $F$ are uniformly bounded in $L^\infty(\R^N)$. Let $z \in \Omega^c$. Then, for every $u \in F$ with $\|u\|_{H^s(\Omega)} \leq 1$, and for every $v \in H^s_{\Omega_\rho,0}$ satisfying $v \equiv 0$ in $\Omega$, it holds
\begin{equation} \label{eq:finitedimensional} \bigg|\iint_{(\Omega^c)^2 \setminus (\Omega_\rho^c)^2} \frac{(\widetilde{u}(x)-\widetilde{u}(y))(v(x)-v(y))}{|x-y|^{N+2s}}\dx\,dy \bigg|^2 = o(|B_\rho|)[v]_{\Omega_\rho,0}^2,\end{equation}
as $\rho\to0$, uniformly with respect to $u$ and $v$.
\end{lem}
\begin{proof}
Throughout the proof, we identify each element of $F$ with its $s$-minimal extension and set $E_r:=\Omega^c\setminus B_r$ for $r>0$.
By the assumption on $F$, we can choose a constant $M>0$ such that
\begin{equation}\label{eq:lem25:boundedness}
\|u\|_{L^\infty(\R^N)}\leq M,
\quad\text{for any }u\in F\text{ with }\|u\|_{H^s(\Omega)}\leq1.
\end{equation}
Fix $\eta_0\in(0,\operatorname{dist}(z,\Omega)/4)$.
By Lemma~\ref{lem:C1estimate}, we have
\begin{equation}\label{eq:lem25:gradient}
\|\nabla u\|_{L^\infty(B_{2\eta_0})}
\leq C,
\quad\text{for any }u\in F\text{ with }\|u\|_{H^s(\Omega)}\leq1,
\end{equation}
where $C>0$ depends on $\eta_0$. Take $\eta\in(0,\eta_0)$ and $\rho\in(0,\min\{\eta/2,\rho_0\})$, where $\rho_0$ is provided by Lemma~\ref{lem:L2estimatezeroinomega}.
Let $u\in F$ satisfy $\|u\|_{H^s(\Omega)}\leq1$, and let $v\in H^s_{\Omega_\rho,0}$ satisfy $v\equiv0$ in $\Omega$.
Noting the decomposition \eqref{eq:decomp0om}, we have
\begin{align}
I_\rho(u,v)&:=\iint_{(\Omega^c)^2\setminus(\Omega_\rho^c)^2}
\frac{(u(x)-u(y))(v(x)-v(y))}{|x-y|^{N+2s}}\dx\,dy\notag\\
&=2\int_{B_\rho}\int_{\Omega^c}
\frac{(u(x)-u(y))(v(x)-v(y))}{|x-y|^{N+2s}}\,dy\dx\notag\\
&\quad-\iint_{B_\rho\times B_\rho}
\frac{(u(x)-u(y))(v(x)-v(y))}{|x-y|^{N+2s}}\dx\,dy.
\label{eq:lem25:decomposition}
\end{align}

Since $\Omega^c=B_\eta\cup E_\eta$ is a disjoint union, we split the first integral on the right-hand side of \eqref{eq:lem25:decomposition} into integrals over $B_\rho\times B_\eta$ and $B_\rho\times E_\eta$.
We first estimate the integral over $B_\rho\times B_\eta$.
For $x\in B_\rho$ and $y\in B_\eta$, the segment joining $x$ to $y$ lies in $B_{2\eta_0}$, and $|x-y|\leq2\eta$.
By the mean value theorem, the Cauchy--Schwarz inequality, and \eqref{eq:lem25:gradient}, we obtain, as in \eqref{eq:lem24:near}, that
\begin{align}
&\left|\int_{B_\rho}\int_{B_\eta}
\frac{(u(x)-u(y))(v(x)-v(y))}{|x-y|^{N+2s}}\,dy\dx\right|^2\notag\\
&\leq\left(\int_{B_\rho}\int_{B_\eta}\frac{(u(x)-u(y))^2}{|x-y|^{N+2s}}\,dy\dx\right)
\left(\int_{B_\rho}\int_{B_\eta}\frac{(v(x)-v(y))^2}{|x-y|^{N+2s}}\,dy\dx\right)\notag\\
&\leq\|\nabla u\|_{L^\infty(B_{2\eta_0})}^2
|\partial B_1(0)|\,|B_\rho|\left(\int_0^{2\eta}h^{1-2s}\,dh\right)[v]^2_{\Omega_\rho,0}
\leq C_1 \,|B_\rho|\,\eta^{2-2s}[v]^2_{\Omega_\rho,0},
\label{eq:lem25:near}
\end{align}
where $C_1 > 0$ does not depend on $\eta$.
Here, the second factor in the first inequality is bounded by $[v]^2_{\Omega_\rho,0}$ because $B_\rho\times B_\eta\subset\R^{2N}\setminus(\Omega_\rho^c)^2$.

Let us now estimate the integral over $B_\rho\times E_\eta$.
For $x\in B_\rho$ and $y\in E_\eta$, we have
\begin{equation}\label{eq:lem25:distance}
|x-y|\geq|z-y|-\rho\geq\frac12|z-y|\geq\frac\eta2.
\end{equation}
Splitting $v(x)-v(y)$ and applying the triangle inequality, we obtain
\begin{align}
&\left|\int_{B_\rho}\int_{E_\eta}
\frac{(u(x)-u(y))(v(x)-v(y))}{|x-y|^{N+2s}}\,dy\dx\right|\notag\\
&\leq\left|\int_{B_\rho}v(x)\left(\int_{E_\eta}
\frac{u(x)-u(y)}{|x-y|^{N+2s}}\,dy\right)\dx\right|
+\left|\int_{E_\eta}v(y)\left(\int_{B_\rho}
\frac{u(x)-u(y)}{|x-y|^{N+2s}}\dx\right)\,dy\right|.
\label{eq:lem25:far-split}
\end{align}
For the first term, \eqref{eq:lem25:boundedness} and \eqref{eq:lem25:distance} give, for any $x\in B_\rho$,
\begin{align}
\left|\int_{E_\eta}\frac{u(x)-u(y)}{|x-y|^{N+2s}}\,dy\right|
&\leq2M\int_{\R^N\setminus B_{\eta/2}(x)}\frac1{|x-y|^{N+2s}}\,dy\notag\\
&=2M|\partial B_1(0)|\int_{\eta/2}^{+\infty}h^{-1-2s}\,dh
=C_2 \eta^{-2s},
\label{eq:lem25:kernel-tail}
\end{align}
where $C_2 > 0$. By \eqref{eq:lem25:kernel-tail}, H\"older's inequality, and Lemma~\ref{lem:L2estimatezeroinomega}, we therefore have
\begin{align}
&\left|\int_{B_\rho}v(x)\left(\int_{E_\eta}
\frac{u(x)-u(y)}{|x-y|^{N+2s}}\,dy\right)\dx\right|^2\notag\\
&\leq C_2^2 \eta^{-4s} \left(\int_{B_\rho}|v|\right)^2
\leq C_2^2 \eta^{-4s} |B_\rho|\int_{B_\rho}v^2
\leq C_3 \eta^{-4s}|B_\rho|\rho^{\frac{2sN}{N+2s}}[v]^2_{\Omega_\rho,0},
\label{eq:lem25:first-far}
\end{align}
where $C_3 > 0$.
\noindent As for the second term in \eqref{eq:lem25:far-split}, set
$$
D(y):=\int_\Omega\frac1{|\xi-y|^{N+2s}}\,d\xi,
\quad y\in\Omega^c.
$$
Since $v\equiv0$ in $\Omega$, the definition of the $H_{\Omega,0}^s$-seminorm gives
\begin{equation}\label{eq:lem25:weighted-norm}
2\int_{\Omega^c}D(y)v(y)^2\,dy=[v]^2_{\Omega,0}\leq[v]^2_{\Omega_\rho,0}.
\end{equation}
Choose $R>0$ such that $\Omega\subset B_{R}$.
For $y\in E_\eta$ and $\xi\in\Omega$, we have \[|\xi-y|\leq R+|z-y|\leq(1+R/\eta)|z-y|,\] and hence
$$
D(y)\geq\frac{|\Omega|}{(1+R/\eta)^{N+2s}|z-y|^{N+2s}}.
$$
Thus, the integration in polar coordinates yields
\begin{align}
\int_{E_\eta}\frac1{D(y)|z-y|^{2N+4s}}\,dy
&\leq\frac{(1+R/\eta)^{N+2s}}{|\Omega|}
\int_{\R^N\setminus B_\eta}\frac1{|z-y|^{N+2s}}\,dy\notag\\
&=C_4 \eta^{-2s}(1+R/\eta)^{N+2s},
\label{eq:lem25:weighted-tail}
\end{align}
where $C_4>0$. On the other hand, by \eqref{eq:lem25:boundedness} and \eqref{eq:lem25:distance}, we have
$$
\left|\int_{B_\rho}\frac{u(x)-u(y)}{|x-y|^{N+2s}}\dx\right|
\leq\frac{C_5 |B_\rho|}{|z-y|^{N+2s}},
\quad\text{for any }y\in E_\eta,
$$
for some $C_5 > 0$. Using this bound, the weighted Cauchy--Schwarz inequality, \eqref{eq:lem25:weighted-norm}, and \eqref{eq:lem25:weighted-tail}, we obtain
\begin{align}
&\left|\int_{E_\eta}v(y)\left(\int_{B_\rho}
\frac{u(x)-u(y)}{|x-y|^{N+2s}}\dx\right)\,dy\right|^2\notag\\
&\leq\frac12[v]^2_{\Omega_\rho,0}\int_{E_\eta}\frac1{D(y)}
\left(\int_{B_\rho}\frac{u(x)-u(y)}{|x-y|^{N+2s}}\dx\right)^2\,dy\notag\\
&\leq2^{2N+4s+1}M^2|B_\rho|^2[v]^2_{\Omega_\rho,0}
\int_{E_\eta}\frac1{D(y)|z-y|^{2N+4s}}\,dy \\ &
\leq C_6 \eta^{-2s}(1+R/\eta)^{N+2s}|B_\rho|^2[v]^2_{\Omega_\rho,0},
\label{eq:lem25:second-far}
\end{align}
where $C_6 > 0$.

Finally, we estimate the last integral in \eqref{eq:lem25:decomposition}.
By \eqref{eq:lem25:gradient}, the Cauchy--Schwarz inequality, and the inclusion $B_\rho\subset B_{2\rho}(x)$ for $x\in B_\rho$, we have
\begin{align}
&\left|\iint_{B_\rho\times B_\rho}
\frac{(u(x)-u(y))(v(x)-v(y))}{|x-y|^{N+2s}}\dx\,dy\right|^2\notag\\
&\leq\|\nabla u\|_{L^\infty(B_{2\eta_0})}^2
\left(\int_{B_\rho}\int_{B_{2\rho}(x)}|x-y|^{2-N-2s}\,dy\dx\right)[v]^2_{\Omega_\rho,0}
\leq C_7\,|B_\rho|\rho^{2-2s}[v]^2_{\Omega_\rho,0},
\label{eq:lem25:ball}
\end{align}
for some $C_7>0$. 

Recalling that $\Omega^c=B_\eta\cup E_\eta$, we combine \eqref{eq:lem25:decomposition}, \eqref{eq:lem25:near}, \eqref{eq:lem25:far-split}, \eqref{eq:lem25:first-far}, \eqref{eq:lem25:second-far}, and \eqref{eq:lem25:ball}, and use $|a_1+a_2+a_3+a_4|^2\leq4\sum_{j=1}^4|a_j|^2$ to obtain
$$
|I_\rho(u,v)|^2
\leq 4|B_\rho|[v]^2_{\Omega_\rho,0}\Bigl(4C_1\eta^{2-2s}
+4C_3 \eta^{-4s}\rho^{\frac{2sN}{N+2s}}+4C_6 \eta^{-2s}(1+R/\eta)^{N+2s}|B_\rho|+C_7\rho^{2-2s}\Bigr).
$$
For a fixed $\eta$, the three terms containing $\rho$ in the parentheses tend to zero as $\rho\to0$.
Since $C_1$ is independent of $\eta$ and $2-2s>0$, first choosing $\eta$ sufficiently small and then $\rho$ sufficiently small yields, for every $\varepsilon>0$, a radius $\rho_\varepsilon>0$ such that
$$
|I_\rho(u,v)|^2\leq\varepsilon |B_\rho|[v]^2_{\Omega_\rho,0},
\quad 0<\rho<\rho_\varepsilon,
$$
for every $u\in F$ with $\|u\|_{H^s(\Omega)}\leq1$, and for every $v\in H^s_{\Omega_\rho,0}$ satisfying $v\equiv0$ in $\Omega$.
This proves \eqref{eq:finitedimensional} uniformly with respect to $u$ and $v$.
\end{proof}

\section{Proof of Theorem~\ref{prop:topological}}\label{sec:topological}

For $z\in \Omega^c$ and $\rho\in(0,\mathrm{dist}(z,\Omega)/2)$, recall the notation $B_\rho=B_\rho(z)$ and $\Omega_\rho=\Omega\cup B_\rho$.
Recall also that any $u\in E_1(\Omega)$ is equal to the $s$-minimal extension of $u|_\Omega$.

We start with two intermediate results.
\begin{prop} \label{prop:lowerbound}
Let $z\in\Omega^c$ and $\rho\in(0,\mathrm{dist}(z,\Omega)/2)$.
Then,
$$ \mu_1(\Omega_\rho) \leq \mu_1(\Omega) + |B_\rho| \inf_{\stackrel{u \in E_1(\Omega)}{\|u\|_{L^2(\Omega)}=1}}\mathcal{D}_z(u) + o(|B_\rho|) \quad \text{as } \rho \to 0,$$
where $\mathcal D_z(u)$ is defined by \eqref{eq:topologicalcoefficient}.
\end{prop}
\begin{proof}
Let $u\in E_1(\Omega)$ satisfy $\|u\|_{L^2(\Omega)}=1$.
We define
 $$ \widehat{u} := u - \frac{1}{|\Omega_\rho|}\int_{\Omega_\rho} u,$$
so that $\int_{\Omega_\rho}\widehat u=0$.
Moreover, it is not hard to see that $\widehat{u} \in H_{\Omega_\rho,0}^s$. 
Thus, by \eqref{eq:variational}, we have
\begin{equation}\label{eq:th12:1}
\mu_1(\Omega_\rho)\leq\frac{\frac{c_{N,s}}2[u]^2_{\Omega_\rho,0}}{\displaystyle\int_{\Omega_\rho}\widehat u^2}=\frac{\mu_1(\Omega)+\frac{c_{N,s}}2\left([u]^2_{\Omega_\rho,0}-[u]^2_{\Omega,0}\right)}{\displaystyle\int_{\Omega_\rho}\widehat u^2}.
\end{equation}
Note that, by \eqref{eq:estimateforlowerbound2} from Lemma~\ref{lem:estimatesforlowerbound},
\begin{align}
\int_{\Omega_\rho}\widehat u^2&=\int_\Omega u^2+\int_{B_\rho}u^2-\frac1{|\Omega_\rho|}\left(\int_{B_\rho}u\right)^2\notag\\
&=1+|B_\rho|\,u(z)^2+o(|B_\rho|),\label{eq:denominatorexpansion}
\end{align}
where $o(|B_\rho|)$ is uniform with respect to $u$.
Indeed, the Cauchy--Schwarz inequality and $|\Omega_\rho|\geq|\Omega|$ give
$$
\frac1{|\Omega_\rho|}\left(\int_{B_\rho}u\right)^2
\leq\frac{|B_\rho|}{|\Omega|}\int_{B_\rho}u^2
\leq C_\Omega|B_\rho|^2=o(|B_\rho|),
$$
where $C_\Omega>0$ is independent of $u$ and $\rho$, since the normalized first eigenfunctions are uniformly bounded in $L^\infty(\R^N)$ by \cite[Proposition~3.4]{mugnaiproiettilippi} and the finite dimensionality of $E_1(\Omega)$.
Consequently, \eqref{eq:denominatorexpansion} yields
\begin{equation}\label{eq:th12:2}
\frac1{\displaystyle\int_{\Omega_\rho}\widehat u^2}
=1-|B_\rho|\,u(z)^2+o(|B_\rho|).
\end{equation}
By Lemma~\ref{lem:C1estimate}, $u(z)^2$ and the integral in \eqref{eq:topologicalcoefficient} are uniformly bounded for normalized $u\in E_1(\Omega)$.
Hence, using \eqref{eq:estimateforlowerbound1} from Lemma~\ref{lem:estimatesforlowerbound} and recalling \eqref{eq:topologicalcoefficient}, we obtain by \eqref{eq:th12:1}, \eqref{eq:denominatorexpansion}, and \eqref{eq:th12:2} that 
\begin{align*}
\mu_1(\Omega_\rho)
&\leq\frac{\mu_1(\Omega)+c_{N,s}|B_\rho|\displaystyle\int_{\Omega^c}\frac{(u(z)-u(y))^2}{|z-y|^{N+2s}}\,dy+o(|B_\rho|)}{1+|B_\rho|\,u(z)^2+o(|B_\rho|)}\\
&=\mu_1(\Omega)+|B_\rho|\,\mathcal D_z(u)+o(|B_\rho|).
\end{align*}
Taking the infimum over all $u\in E_1(\Omega)$ with $\|u\|_{L^2(\Omega)}=1$, we obtain the required assertion.
\end{proof}

\begin{lem}\label{lem:eigenfunctionestimates}
Let $z\in\Omega^c$ and $\rho\in(0,\mathrm{dist}(z,\Omega)/2)$.
Let $u_\rho$ be an eigenfunction corresponding to $\mu_1(\Omega_\rho)$ such that $\int_{\Omega_\rho}u_\rho^2=1$.
Let $w_\rho$ be the $s$-minimal extension, relative to $\Omega$, of $\left.u_\rho\right|_\Omega$, and set
$$
v_\rho:=u_\rho-w_\rho
\quad\text{and}\quad
\overline w_\rho:=\frac1{|\Omega|}\int_\Omega w_\rho.
$$
Then, as $\rho\to0$,
\begin{equation}
\label{eq:lem32:estimates}
\begin{gathered}
\mu_1(\Omega_\rho)\to\mu_1(\Omega),
\quad\|w_\rho\|_{L^2(\Omega)}\to1,
\quad\overline w_\rho\to0,\\
[v_\rho]^2_{\Omega_\rho,0}=O(|B_\rho|),
\quad\int_{B_\rho}v_\rho^2=o(|B_\rho|),
\quad\overline w_\rho=O(|B_\rho|),
\quad\|w_\rho\|_{H^s(\Omega)}\leq C,
\end{gathered}
\end{equation}
where $C>0$ is independent of $\rho$.
\end{lem}
\begin{proof}
Since $v_\rho\equiv0$ in $\Omega$, the functions $w_\rho+t v_\rho$, $t\in\R$, are extensions of $\left.u_\rho\right|_\Omega$.
The minimizing property of $w_\rho$ implies that the derivative of $t\mapsto[w_\rho+t v_\rho]^2_{\Omega,0}$ at $t=0$ vanishes, and hence
\begin{equation}\label{eq:lem32:orthogonality}
\iint_{\R^{2N}\setminus(\Omega^c)^2}
\frac{(w_\rho(x)-w_\rho(y))(v_\rho(x)-v_\rho(y))}{|x-y|^{N+2s}}\dx\,dy=0.
\end{equation}
Using \eqref{eq:seminorm-decomposition} with $D=\Omega_\rho$, the identity $u_\rho=w_\rho+v_\rho$, and \eqref{eq:lem32:orthogonality}, we obtain
\begin{align}
\mu_1(\Omega_\rho)
&=\frac{c_{N,s}}2[u_\rho]^2_{\Omega_\rho,0}
=\frac{c_{N,s}}2[u_\rho]^2_{\Omega,0}
+\frac{c_{N,s}}2\iint_{(\Omega^c)^2\setminus(\Omega_\rho^c)^2}
\frac{(u_\rho(x)-u_\rho(y))^2}{|x-y|^{N+2s}}\dx\,dy\notag\\
&=\frac{c_{N,s}}2[w_\rho]^2_{\Omega,0}+\frac{c_{N,s}}2[v_\rho]^2_{\Omega,0}
+\frac{c_{N,s}}2\iint_{(\Omega^c)^2\setminus(\Omega_\rho^c)^2}
\frac{(u_\rho(x)-u_\rho(y))^2}{|x-y|^{N+2s}}\dx\,dy.
\label{eq:mu1firstdecomposition}
\end{align}
By Proposition~\ref{prop:lowerbound}, there exists $C_1>0$ such that, for all sufficiently small $\rho$,
\begin{equation}\label{eq:lem32:eigenvalueupper}
\mu_1(\Omega_\rho)\leq\mu_1(\Omega)+C_1|B_\rho|\leq\mu_1(\Omega)+1.
\end{equation}
Since $w_\rho=u_\rho$ in $\Omega$, \eqref{eq:mu1firstdecomposition} and \eqref{eq:lem32:eigenvalueupper} provide the existence of $C>0$, independent of $\rho$, such that
\begin{equation}\label{eq:lem32:Hs-w}
\|w_\rho\|_{H^s(\Omega)}^2
\leq1+[w_\rho]^2_{\Omega,0}
\leq C.
\end{equation}
Again by \eqref{eq:mu1firstdecomposition} and \eqref{eq:lem32:eigenvalueupper}, we also have
\begin{equation}\label{eq:lem32:seminormbounds}
[u_\rho]^2_{\Omega_\rho,0}=\frac{2\mu_1(\Omega_\rho)}{c_{N,s}}\leq C_2
\quad\text{and}\quad
[w_\rho]^2_{\Omega,0}\leq\frac{2\mu_1(\Omega_\rho)}{c_{N,s}}\leq C_3,
\end{equation}
for some $C_2$, $C_3 > 0$. Set $\delta := \text{dist}(z,\Omega) > 0$, $V:=B_{\delta/2}$, and take $\rho$ sufficiently small that $B_\rho\subset V$.
By Lemma~\ref{lem:C1estimate} and \eqref{eq:lem32:Hs-w}, we obtain
\begin{equation}\label{eq:lem32:local-w}
0\leq \frac{1}{2}\left([w_\rho]^2_{\Omega_\rho,0}-[w_\rho]^2_{\Omega,0}\right)\leq C_4 |B_\rho|
\quad\text{and}\quad
\int_{B_\rho}w_\rho^2\leq |B_\rho|\,\|w_\rho\|_{L^\infty(V)}^2\leq C_5 |B_\rho|,
\end{equation}
where $C_4$, $C_5 > 0$. By the elementary inequality $|a-b|^2\leq2|a|^2+2|b|^2$, \eqref{eq:lem32:seminormbounds}, and \eqref{eq:lem32:local-w}, we have
\begin{equation}\label{eq:lem32:bounded-v}
\frac{1}{2} [v_\rho]^2_{\Omega_\rho,0}
\leq [u_\rho]^2_{\Omega_\rho,0}+ [w_\rho]^2_{\Omega_\rho,0}
\leq C_2 + C_3 + 2C_4|B_\rho|.
\end{equation}
Since $v_\rho\equiv0$ in $\Omega$, Lemma~\ref{lem:L2estimatezeroinomega} and \eqref{eq:lem32:local-w} give 
\begin{equation}\label{eq:L2estimateurho}
\int_{B_\rho}u_\rho^2
\leq2\int_{B_\rho}w_\rho^2+2\int_{B_\rho}v_\rho^2
\leq2C_5|B_\rho|+2C_0\rho^{\frac{2sN}{N+2s}}[v_\rho]^2_{\Omega_\rho,0}.
\end{equation}
In view of \eqref{eq:lem32:bounded-v}, the right-hand side of \eqref{eq:L2estimateurho} tends to zero as $\rho\to0$.
Therefore,
\begin{equation}\label{eq:wrhoL2norm}
\|w_\rho\|_{L^2(\Omega)}^2
=\|u_\rho\|_{L^2(\Omega)}^2
=1-\int_{B_\rho}u_\rho^2
\geq1-2C_5|B_\rho|-2C_0\rho^{\frac{2sN}{N+2s}}[v_\rho]^2_{\Omega_\rho,0},
\end{equation}
and hence $\|w_\rho\|_{L^2(\Omega)}\to1$ as $\rho\to0$.
Moreover, noting that $\overline w_\rho=-|\Omega|^{-1}\int_{B_\rho}u_\rho$ in view of $\int_{\Omega_\rho}u_\rho=0$, the Cauchy--Schwarz inequality gives
\begin{equation}\label{eq:estimateaverage}
|\Omega|\,\overline w_\rho^2
=\frac1{|\Omega|}\left(\int_{B_\rho}u_\rho\right)^2
\leq\frac{|B_\rho|}{|\Omega|}\int_{B_\rho}u_\rho^2.
\end{equation}
Thus, $\overline w_\rho\to0$ as $\rho\to0$.
Let us now set
$$
\widehat w_\rho:=w_\rho-\overline w_\rho.
$$
The mean of $\widehat w_\rho$ in $\Omega$ is zero, and $\|\widehat w_\rho\|_{L^2(\Omega)}^2=\|w_\rho\|_{L^2(\Omega)}^2-|\Omega|\,\overline w_\rho^2\to1$.
Hence, $\widehat w_\rho$ is nonzero and admissible in \eqref{eq:variational} after normalization for all sufficiently small $\rho$. 
Using \eqref{eq:mu1firstdecomposition} and \eqref{eq:variational}, we obtain
\begin{equation}\label{eq:inequalityforliminf}
\mu_1(\Omega_\rho)
\geq\frac{c_{N,s}}2[w_\rho]^2_{\Omega,0}
=\frac{c_{N,s}}2[\widehat w_\rho]^2_{\Omega,0}
\geq\mu_1(\Omega)\left(\|w_\rho\|_{L^2(\Omega)}^2-|\Omega|\,\overline w_\rho^2\right).
\end{equation}
Taking the lower limit in \eqref{eq:inequalityforliminf}, we arrive at \[\mu_1(\Omega)\leq\liminf_{\rho\to0}\mu_1(\Omega_\rho).\]
Together with Proposition~\ref{prop:lowerbound}, this proves $\mu_1(\Omega_\rho)\to\mu_1(\Omega)$.

Applying the elementary inequality $|a+b|^2\geq\frac12|a|^2-|b|^2$ with $a=v_\rho(x)-v_\rho(y)$ and $b=w_\rho(x)-w_\rho(y)$ in \eqref{eq:mu1firstdecomposition}, and then using \eqref{eq:seminorm-decomposition} and \eqref{eq:lem32:local-w}, we obtain
\begin{align}
\mu_1(\Omega_\rho)
&\geq\frac{c_{N,s}}2[w_\rho]^2_{\Omega,0}+\frac{c_{N,s}}2[v_\rho]^2_{\Omega,0}
+\frac{c_{N,s}}4\iint_{(\Omega^c)^2\setminus(\Omega_\rho^c)^2}
\frac{(v_\rho(x)-v_\rho(y))^2}{|x-y|^{N+2s}}\dx\,dy\notag\\
&\quad-\frac{c_{N,s}}2\iint_{(\Omega^c)^2\setminus(\Omega_\rho^c)^2}
\frac{(w_\rho(x)-w_\rho(y))^2}{|x-y|^{N+2s}}\dx\,dy\notag\\
&\geq\frac{c_{N,s}}2[w_\rho]^2_{\Omega,0}+\frac{c_{N,s}}4[v_\rho]^2_{\Omega_\rho,0}
-\frac{c_{N,s}}2\left([w_\rho]^2_{\Omega_\rho,0}-[w_\rho]^2_{\Omega,0}\right)\notag\\
&\geq\frac{c_{N,s}}2[w_\rho]^2_{\Omega,0}+\frac{c_{N,s}}4[v_\rho]^2_{\Omega_\rho,0}-c_{N,s}C_4|B_\rho|.
\label{eq:longchainmu1}
\end{align}
To estimate the $w_\rho$-term in \eqref{eq:longchainmu1}, we use \eqref{eq:inequalityforliminf}, \eqref{eq:wrhoL2norm}, \eqref{eq:estimateaverage}, and \eqref{eq:L2estimateurho} to obtain, for $|B_\rho|\leq|\Omega|$,
\begin{align}
\frac{c_{N,s}}2[w_\rho]^2_{\Omega,0}
&\geq\mu_1(\Omega)\left(1-\int_{B_\rho}u_\rho^2-|\Omega|\,\overline w_\rho^2\right)
\geq\mu_1(\Omega)\left(1-2\int_{B_\rho}u_\rho^2\right)\notag\\
&\geq\mu_1(\Omega)-4\mu_1(\Omega)C_5 |B_\rho|
-4\mu_1(\Omega)C_0\rho^{\frac{2sN}{N+2s}}[v_\rho]^2_{\Omega_\rho,0}.
\label{eq:lem32:lower-w}
\end{align}
Combining \eqref{eq:lem32:eigenvalueupper}, \eqref{eq:longchainmu1}, and \eqref{eq:lem32:lower-w}, we obtain
\begin{equation}\label{eq:lem32:absorption}
\left(\frac{c_{N,s}}4-4\mu_1(\Omega)C_0\rho^{\frac{2sN}{N+2s}}\right)[v_\rho]^2_{\Omega_\rho,0}
\leq C_6 |B_\rho|
\end{equation}
for some $C_6 > 0$ independent of $\rho$. If $\rho$ is sufficiently small, then \eqref{eq:lem32:absorption} yields
\begin{equation}\label{eq:Hsnormvrho}
[v_\rho]^2_{\Omega_\rho,0}
=O(|B_\rho|).
\end{equation}
By \eqref{eq:L2estimateurho} and \eqref{eq:Hsnormvrho}, we have $\int_{B_\rho}u_\rho^2\dx=O(|B_\rho|)$, and hence \eqref{eq:estimateaverage} gives
\begin{equation}\label{eq:estimateaveragesharp}
|\Omega|\,\overline w_\rho^2
\leq\frac{|B_\rho|}{|\Omega|}\int_{B_\rho}u_\rho^2
=O(|B_\rho|^2).
\end{equation}
Finally, by Lemma~\ref{lem:L2estimatezeroinomega} and \eqref{eq:Hsnormvrho}, we obtain
\begin{equation}\label{eq:L2normvrho}
\int_{B_\rho}v_\rho^2
\leq C_0\rho^{\frac{2sN}{N+2s}}[v_\rho]^2_{\Omega_\rho,0}
=O\left(\rho^{\frac{2sN}{N+2s}}|B_\rho|\right)=o(|B_\rho|).
\end{equation}
Recalling \eqref{eq:lem32:Hs-w}, we have proved all the assertions in \eqref{eq:lem32:estimates}.
\end{proof}

Now we are ready to establish Theorem~\ref{prop:topological}.
\begin{proof}[Proof of Theorem~\ref{prop:topological}]
Proposition~\ref{prop:lowerbound} already gives the required upper bound, so it remains to establish the corresponding lower bound.
Let $u_\rho,w_\rho,v_\rho$, and $\overline w_\rho$ be as in Lemma~\ref{lem:eigenfunctionestimates}, and set $\widehat w_\rho=w_\rho-\overline w_\rho$.
Consider the $L^2(\Omega)$-orthogonal decomposition
$$
\widehat w_\rho=e_\rho+h_\rho,
\quad e_\rho\in E_1(\Omega),
\quad h_\rho\in E_1(\Omega)^\perp.
$$
Recall that $e_\rho$ coincides with the $s$-minimal extension of $e_\rho|_\Omega$.
The linearity of \eqref{eq:minimalextension} implies that $h_\rho$ also equals the $s$-minimal extension of $h_\rho|_\Omega$.
Since $\widehat w_\rho$ and $e_\rho$ have zero mean in $\Omega$, so does $h_\rho$.

Let us outline the proof.
Substituting $u_\rho=w_\rho+v_\rho$ into the integral term of \eqref{eq:mu1firstdecomposition}, expanding the square, and using \eqref{eq:domain-decomposition} and \eqref{eq:seminorm-decomposition}, we obtain
\begin{equation}\label{eq:mu1seconddecomposition}
\mu_1(\Omega_\rho)
=\frac{c_{N,s}}2\left([w_\rho]^2_{\Omega_\rho,0}-[w_\rho]^2_{\Omega,0}\right)
+\frac{c_{N,s}}2[w_\rho]^2_{\Omega,0}+\frac{c_{N,s}}2[v_\rho]^2_{\Omega_\rho,0}+c_{N,s}J_\rho,
\end{equation}
where
\begin{equation}\label{eq:thm33:mixedterm}
J_\rho:=\iint_{(\Omega^c)^2\setminus(\Omega_\rho^c)^2}
\frac{(w_\rho(x)-w_\rho(y))(v_\rho(x)-v_\rho(y))}{|x-y|^{N+2s}}\dx\,dy.
\end{equation}
Our aim is to obtain a lower bound for the right-hand side of \eqref{eq:mu1seconddecomposition}.
The third term is nonnegative and can be discarded.
We first use the gap between $\mu_1(\Omega)$ and the next distinct eigenvalue to control $h_\rho$ and show that $\|e_\rho\|_{L^2(\Omega)}^2=1+O(|B_\rho|)$.
We then derive expansions in terms of $e_\rho$ for $\int_{B_\rho}u_\rho^2\dx$ and the first term in \eqref{eq:mu1seconddecomposition}, and show that $J_\rho=o(|B_\rho|)$.
We next use the expansion of $\int_{B_\rho}u_\rho^2\dx$ and the variational characterization of $\mu_1(\Omega)$ to estimate the second term in \eqref{eq:mu1seconddecomposition} from below.
The combination of the estimates for the first and second terms in \eqref{eq:mu1seconddecomposition} gives $\mathcal D_z(e_\rho)$ as the coefficient of $|B_\rho|$.
Finally, we normalize $e_\rho$ in $L^2(\Omega)$ to estimate $\mathcal D_z(e_\rho)$ from below.
Together with the remaining estimates, this yields the required lower bound.

Set $\delta := \text{dist}(z,\Omega) > 0$ and $V:=B_{\delta/2}$. We take $\rho$ sufficiently small that $B_\rho\subset V$.
By Lemma~\ref{lem:C1estimate} and \eqref{eq:lem32:estimates}, we have
$$
\int_{B_\rho}u_\rho^2
\leq2\int_{B_\rho}w_\rho^2+2\int_{B_\rho}v_\rho^2
\leq C_V|B_\rho|+o(|B_\rho|),
$$
for some $C_V > 0$. The normalization of $u_\rho$ and the identity $w_\rho=u_\rho$ in $\Omega$ imply
$$
\|\widehat w_\rho\|_{L^2(\Omega)}^2=\|w_\rho\|_{L^2(\Omega)}^2-|\Omega|\,\overline w_\rho^2\leq\|w_\rho\|_{L^2(\Omega)}^2\leq1.
$$
Also recalling from \eqref{eq:lem32:estimates} that $\overline w_\rho=O(|B_\rho|)$, we obtain, for all sufficiently small $\rho$,
\begin{equation}\label{eq:thm33:normdeficit}
0\leq1-\|\widehat w_\rho\|_{L^2(\Omega)}^2
=\int_{B_\rho}u_\rho^2+|\Omega|\,\overline w_\rho^2
\leq C_1 |B_\rho|,
\end{equation}
where $C_1 > 0$. By Proposition~\ref{prop:lowerbound}, we can choose $C_2>0$, independent of $\rho$, such that
\begin{equation}\label{eq:thm33:energyupper}
\frac{c_{N,s}}2[\widehat w_\rho]^2_{\Omega,0}
=\frac{c_{N,s}}2[w_\rho]^2_{\Omega,0}
\leq\frac{c_{N,s}}2[u_\rho]^2_{\Omega_\rho,0}
=\mu_1(\Omega_\rho)\leq\mu_1(\Omega)+C_2|B_\rho|,
\end{equation}
where the first inequality follows from the minimizing property of $w_\rho$ and the inclusion $\Omega\subset\Omega_\rho$.

Let $\mu_*(\Omega)$ be the smallest eigenvalue of \eqref{eq:eigenvalueproblem} strictly larger than $\mu_1(\Omega)$.
The standard Courant--Fischer minimax characterization of $\mu_*(\Omega)$ (see, e.g., \cite[Section~2.2]{bobkovparini}) yields
\begin{equation}\label{eq:thm33:nextvariational}
\mu_*(\Omega)=\min \left\{ \frac{\frac{c_{N,s}}{2}[u]^2_{\Omega,0}}{\|u\|_{L^2(\Omega)}^2}\,\bigg|\, u\in H^s_{\Omega,0},\, u\not\equiv0\text{ in }\Omega,\, \int_\Omega u=0,\, u\perp E_1(\Omega) \right\}.
\end{equation}
Since $h_\rho\perp E_1(\Omega)$ and $\int_\Omega h_\rho=0$, it is admissible in \eqref{eq:thm33:nextvariational} whenever $h_\rho\not\equiv0$ in $\Omega$.
If $h_\rho\equiv0$ in $\Omega$, then the following estimate is immediate.
Using \eqref{eq:thm33:normdeficit}, \eqref{eq:thm33:energyupper}, and \eqref{eq:thm33:nextvariational}, together with the eigenvalue equation for $e_\rho$ and $\int_\Omega e_\rho h_\rho\dx=0$, we obtain
\begin{align}
(\mu_*(\Omega)-\mu_1(\Omega))\|h_\rho\|_{L^2(\Omega)}^2
&\leq\frac{c_{N,s}}2[h_\rho]^2_{\Omega,0}-\mu_1(\Omega)\|h_\rho\|_{L^2(\Omega)}^2\notag\\
&=\frac{c_{N,s}}2[\widehat w_\rho]^2_{\Omega,0}-\mu_1(\Omega)\|\widehat w_\rho\|_{L^2(\Omega)}^2
\leq C_3 |B_\rho|,
\label{eq:thm33:spectralgap}
\end{align}
where $C_3>0$. In particular, \eqref{eq:thm33:spectralgap} bounds both $\|h_\rho\|_{L^2(\Omega)}^2$ and $[h_\rho]^2_{\Omega,0}$, and hence
\begin{equation}\label{eq:Hshrho}
\|h_\rho\|_{H^s(\Omega)}^2
\leq\frac{C_3}{\mu_*(\Omega)-\mu_1(\Omega)}
\left(1+\frac{2\mu_*(\Omega)}{c_{N,s}}\right)|B_\rho|
=:C_4|B_\rho|.
\end{equation}
The $L^2(\Omega)$-orthogonality and \eqref{eq:thm33:normdeficit} imply $\|e_\rho\|_{L^2(\Omega)}^2\leq\|\widehat w_\rho\|_{L^2(\Omega)}^2\leq1$.
Using \eqref{eq:thm33:normdeficit} and \eqref{eq:thm33:spectralgap}, we therefore obtain
\begin{equation}\label{eq:thm33:projectionnorm}
0\leq1-\|e_\rho\|_{L^2(\Omega)}^2
=1-\|\widehat w_\rho\|_{L^2(\Omega)}^2+\|h_\rho\|_{L^2(\Omega)}^2
\leq C_5|B_\rho|,
\end{equation}
where $C_5 = C_1 + C_4$. Since $e_\rho\in E_1(\Omega)$, \eqref{eq:thm33:projectionnorm} gives
\begin{equation}\label{eq:thm33:boundedprojection}
\|e_\rho\|_{H^s(\Omega)}^2
\leq\left(1+\frac{2\mu_1(\Omega)}{c_{N,s}}\right)\|e_\rho\|_{L^2(\Omega)}^2
\leq C_6.
\end{equation}
The finite dimensionality of $E_1(\Omega)$ and \cite[Proposition~3.4]{mugnaiproiettilippi} ensure that its bounded subsets satisfy the $L^\infty(\R^N)$ assumption in Lemmas~\ref{lem:estimatesforlowerbound} and \ref{lem:finitedimensional}.
Thus, these lemmas apply uniformly to the family $e_\rho$.

Let us now estimate the $L^2(B_\rho)$-norm of $u_\rho=\overline w_\rho+e_\rho+h_\rho+v_\rho$.
By \eqref{eq:estimateforlowerbound2} from Lemma~\ref{lem:estimatesforlowerbound}, \eqref{eq:thm33:boundedprojection}, and Lemma~\ref{lem:C1estimate},
\begin{equation}\label{eq:thm33:local-e}
\int_{B_\rho}e_\rho^2=|B_\rho|\,e_\rho(z)^2+o(|B_\rho|)=O(|B_\rho|).
\end{equation}
Moreover, Lemma~\ref{lem:C1estimate} and \eqref{eq:Hshrho} give
\begin{equation}\label{eq:thm33:local-h}
\int_{B_\rho}h_\rho^2
\leq|B_\rho|\,\|h_\rho\|_{L^\infty(V)}^2
\leq C_7|B_\rho|^2,
\end{equation}
where $C_7 > 0$. Together with \eqref{eq:lem32:estimates} and the decomposition $u_\rho-e_\rho=\overline w_\rho+h_\rho+v_\rho$, the inequality \eqref{eq:thm33:local-h} yields
$$
\int_{B_\rho}(u_\rho-e_\rho)^2
\leq3|B_\rho|\,\overline w_\rho^2+3\int_{B_\rho}h_\rho^2+3\int_{B_\rho}v_\rho^2
=o(|B_\rho|).
$$
Hence, by noting that $u_\rho^2-e_\rho^2=2e_\rho(u_\rho-e_\rho)+(u_\rho-e_\rho)^2$ and applying the Cauchy--Schwarz inequality and \eqref{eq:thm33:local-e}, we obtain
$$
\left|\int_{B_\rho}u_\rho^2-\int_{B_\rho}e_\rho^2\right|
\leq2\|e_\rho\|_{L^2(B_\rho)}\|u_\rho-e_\rho\|_{L^2(B_\rho)}+\|u_\rho-e_\rho\|_{L^2(B_\rho)}^2
=o(|B_\rho|).
$$
Consequently,
\begin{equation}\label{eq:L2normurho}
\int_{B_\rho}u_\rho^2=|B_\rho|\,e_\rho(z)^2+o(|B_\rho|).
\end{equation}

Let us now estimate the difference $[w_\rho]^2_{\Omega_\rho,0}-[w_\rho]^2_{\Omega,0}$.
For this purpose, we first apply \eqref{eq:lemmaestimatedifference} from Lemma~\ref{lem:C1estimate} to $e_\rho$ and $h_\rho$.
Using \eqref{eq:Hshrho} and \eqref{eq:thm33:boundedprojection}, we obtain
\begin{align}
0\leq[e_\rho]^2_{\Omega_\rho,0}-[e_\rho]^2_{\Omega,0}&\leq C_8|B_\rho|,\notag\\
0\leq[h_\rho]^2_{\Omega_\rho,0}-[h_\rho]^2_{\Omega,0}&\leq C_9|B_\rho|^2,
\label{eq:thm33:addedforms}
\end{align}
for some $C_8$, $C_9 > 0$. The Cauchy--Schwarz inequality on $(\Omega^c)^2\setminus(\Omega_\rho^c)^2$ and \eqref{eq:seminorm-decomposition} then give
\begin{align*}
&\left|\iint_{(\Omega^c)^2\setminus(\Omega_\rho^c)^2}
\frac{(e_\rho(x)-e_\rho(y))(h_\rho(x)-h_\rho(y))}{|x-y|^{N+2s}}\dx\,dy\right|^2\\
&\leq\left([e_\rho]^2_{\Omega_\rho,0}-[e_\rho]^2_{\Omega,0}\right)
\left([h_\rho]^2_{\Omega_\rho,0}-[h_\rho]^2_{\Omega,0}\right)
\leq C_{10} |B_\rho|^3,
\end{align*}
where $C_{10} > 0$. Since adding a constant to a function does not change its fractional seminorm, we expand the square in the integral representation \eqref{eq:seminorm-decomposition} and apply \eqref{eq:estimateforlowerbound1} from Lemma~\ref{lem:estimatesforlowerbound} to obtain the following expansion:
\begin{align}
\frac{c_{N,s}}2\left([w_\rho]^2_{\Omega_\rho,0}-[w_\rho]^2_{\Omega,0}\right)
&=\frac{c_{N,s}}2\left([e_\rho]^2_{\Omega_\rho,0}-[e_\rho]^2_{\Omega,0}\right)+O(|B_\rho|^2)+O(|B_\rho|^{3/2})\notag\\
&=c_{N,s}|B_\rho|\int_{\Omega^c}\frac{(e_\rho(z)-e_\rho(y))^2}{|z-y|^{N+2s}}\,dy+o(|B_\rho|).
\label{eq:wrhodifference}
\end{align}

Let us next estimate $J_\rho$ defined in \eqref{eq:thm33:mixedterm}.
Applying \eqref{eq:finitedimensional} from Lemma~\ref{lem:finitedimensional} to $e_\rho$ and using \eqref{eq:lem32:estimates}, we obtain
\begin{align*}
&\left|\iint_{(\Omega^c)^2\setminus(\Omega_\rho^c)^2}
\frac{(e_\rho(x)-e_\rho(y))(v_\rho(x)-v_\rho(y))}{|x-y|^{N+2s}}\dx\,dy\right|^2\\
&= o(|B_\rho|)[v_\rho]^2_{\Omega_\rho,0} \|e_\rho\|_{H^s(\Omega)}^2=o(|B_\rho|^2).
\end{align*}
For the term involving $h_\rho$ and $v_\rho$, we apply the Cauchy--Schwarz inequality and \eqref{eq:seminorm-decomposition}, and then use \eqref{eq:thm33:addedforms} and \eqref{eq:lem32:estimates} to obtain
\begin{align*}
&\left|\iint_{(\Omega^c)^2\setminus(\Omega_\rho^c)^2}
\frac{(h_\rho(x)-h_\rho(y))(v_\rho(x)-v_\rho(y))}{|x-y|^{N+2s}}\dx\,dy\right|^2\\
&\leq\left([h_\rho]^2_{\Omega_\rho,0}-[h_\rho]^2_{\Omega,0}\right)[v_\rho]^2_{\Omega_\rho,0}
=O(|B_\rho|^3).
\end{align*}
Both mixed integrals are therefore $o(|B_\rho|)$, and hence
\begin{equation}\label{eq:crossproductwrho}
J_\rho=o(|B_\rho|).
\end{equation}

To estimate $[w_\rho]^2_{\Omega,0}$, we apply \eqref{eq:variational} to $\widehat w_\rho$ and use \eqref{eq:L2normurho} together with $\overline w_\rho=O(|B_\rho|)$ from Lemma~\ref{lem:eigenfunctionestimates}.
This gives
\begin{align}
\frac{c_{N,s}}2[w_\rho]^2_{\Omega,0}
&\geq\mu_1(\Omega)\|\widehat w_\rho\|_{L^2(\Omega)}^2
=\mu_1(\Omega)\left(1-\int_{B_\rho}u_\rho^2-|\Omega|\,\overline w_\rho^2\right)\notag\\
&=\mu_1(\Omega)-\mu_1(\Omega)|B_\rho|\,e_\rho(z)^2+o(|B_\rho|).
\label{eq:almostfinallowerbound}
\end{align}
The combination of this estimate with \eqref{eq:wrhodifference} gives the correction term $|B_\rho|\,\mathcal D_z(e_\rho)$ in the lower bound for \eqref{eq:mu1seconddecomposition}.
Let us estimate $\mathcal D_z(e_\rho)$ from below.
For any $u\in E_1(\Omega)$ with $\|u\|_{L^2(\Omega)}=1$, the eigenvalue equation gives
$$
\|u\|_{H^s(\Omega)}^2\leq1+[u]^2_{\Omega,0}=1+\frac{2\mu_1(\Omega)}{c_{N,s}}.
$$
Since $z\in V$, Lemma~\ref{lem:C1estimate} therefore yields
$$
\int_{\Omega^c}\frac{(u(z)-u(y))^2}{|z-y|^{N+2s}}\,dy\leq C_{11}
\quad\text{and}\quad
|u(z)|^2\leq\|u\|_{\mathcal{C}^1(V)}^2\leq C_{12}
$$
with $C_{11}$, $C_{12} > 0$. Applying the triangle inequality to \eqref{eq:topologicalcoefficient}, we obtain
$$
|\mathcal D_z(u)|\leq c_{N,s}\int_{\Omega^c}\frac{(u(z)-u(y))^2}{|z-y|^{N+2s}}\,dy+\mu_1(\Omega)|u(z)|^2\leq C_{13}
$$
for some $C_{13}>0$. By \eqref{eq:thm33:projectionnorm}, we have $e_\rho\not\equiv0$ in $\Omega$ for all sufficiently small $\rho$.
Thus, the quadratic homogeneity of $\mathcal D_z$ and \eqref{eq:thm33:projectionnorm} imply
\begin{align}
\mathcal D_z(e_\rho)
&=\|e_\rho\|_{L^2(\Omega)}^2\,\mathcal D_z\left(\frac{e_\rho}{\|e_\rho\|_{L^2(\Omega)}}\right)
=\mathcal D_z\left(\frac{e_\rho}{\|e_\rho\|_{L^2(\Omega)}}\right)+O(|B_\rho|)\notag\\
&\geq\inf_{\substack{u\in E_1(\Omega)\\\|u\|_{L^2(\Omega)}=1}}\mathcal D_z(u)-O(|B_\rho|).
\label{eq:thm33:normalizedcoefficient}
\end{align}

Substituting now \eqref{eq:wrhodifference}, \eqref{eq:crossproductwrho}, and \eqref{eq:almostfinallowerbound} into \eqref{eq:mu1seconddecomposition}, and discarding the nonnegative $v_\rho$-term, we obtain
\begin{align*}
\mu_1(\Omega_\rho)
&\geq\mu_1(\Omega)+|B_\rho|\,\mathcal D_z(e_\rho)+o(|B_\rho|)\\
&\geq\mu_1(\Omega)+|B_\rho|\,\inf_{\substack{u\in E_1(\Omega)\\\|u\|_{L^2(\Omega)}=1}}\mathcal D_z(u)+o(|B_\rho|),
\end{align*}
where \eqref{eq:thm33:normalizedcoefficient} produces an $O(|B_\rho|^2)$ error, which is absorbed into $o(|B_\rho|)$.
Together with Proposition~\ref{prop:lowerbound}, this proves the required assertion.
\end{proof}

\section{Proof of Theorem~\ref{thm:nonexistence}}\label{sec:nonexistence}
First, we prove that the shape optimization problem \eqref{eq:maximization} does not admit a maximizer.
Choose $R>0$ such that $\overline\Omega\subset B_R(0)$.
If $u\in E_1(\Omega)$ and $\|u\|_{L^2(\Omega)}=1$, then $\int_\Omega u=0$, and \eqref{eq:minimalextension} gives
$$
u(z)=\frac{\displaystyle\int_\Omega u(y)\left(|z-y|^{-N-2s}-|z|^{-N-2s}\right)\,dy}{\displaystyle\int_\Omega|z-y|^{-N-2s}\,dy},\quad |z|>2R.
$$
For any $y\in\Omega$ and $t\in[0,1]$, we have $|z-ty|\geq|z|-R$.
Hence, the mean value theorem gives
$$
\bigl||z-y|^{-N-2s}-|z|^{-N-2s}\bigr|\leq(N+2s)R(|z|-R)^{-N-2s-1}.
$$
Using this estimate, the Cauchy--Schwarz inequality, and the normalization of $u$, we obtain
$$
\left|\int_\Omega u(y)\left(|z-y|^{-N-2s}-|z|^{-N-2s}\right)\,dy\right|\leq(N+2s)R(|z|-R)^{-N-2s-1}|\Omega|^{1/2}.
$$
Moreover,
$$
\int_\Omega|z-y|^{-N-2s}\,dy\geq|\Omega|(|z|+R)^{-N-2s}.
$$
Consequently, there exists $C>0$, independent of $u$ and $z$, such that
\begin{equation}\label{eq:uniformfarfield}
|u(z)|\leq\frac{(N+2s)R}{|\Omega|^{1/2}}\frac{(|z|+R)^{N+2s}}{(|z|-R)^{N+2s+1}}\leq\frac{C}{|z|},\quad |z|>2R,
\end{equation}
for every $u\in E_1(\Omega)$ with $\|u\|_{L^2(\Omega)}=1$.
The integral in the definition of $\mathcal D_z(u)$ is nonnegative.
Thus, \eqref{eq:uniformfarfield} yields
$$
\inf_{\substack{u\in E_1(\Omega)\\\|u\|_{L^2(\Omega)}=1}}\mathcal D_z(u)+\frac{2s\mu_1(\Omega)}{N|\Omega|}
\geq\mu_1(\Omega)\left(\frac{2s}{N|\Omega|}-\frac{C^2}{|z|^2}\right).
$$
Since $\mu_1(\Omega)>0$, we can fix $z$ sufficiently far from $\Omega$ so that
\begin{equation}\label{eq:positivecoefficient}
\inf_{\substack{u\in E_1(\Omega)\\\|u\|_{L^2(\Omega)}=1}}\mathcal D_z(u)+\frac{2s\mu_1(\Omega)}{N|\Omega|}>0.
\end{equation}
For $\rho\in(0,\mathrm{dist}(z,\Omega)/2)$, define
$$
\widehat\Omega_\rho:=\left(\frac{|\Omega|}{|\Omega|+|B_\rho(z)|}\right)^{1/N}\bigl(\Omega\cup B_\rho(z)\bigr).
$$
The boundaries of $\Omega$ and $B_\rho(z)$ are separated, so $\widehat\Omega_\rho$ is a bounded Lipschitz open set, and $|\widehat\Omega_\rho|=|\Omega|$.
Changing variables in \eqref{eq:variational}, we get 
\begin{equation}\label{eq:eigenvaluescaling}
\mu_1(tD)=t^{-2s}\mu_1(D),\quad\text{for any }t>0
\end{equation}
and any nonempty bounded Lipschitz open set $D$.
As $\rho\to0$, Taylor's formula gives
\begin{equation}\label{eq:scalingfactor}
\left(\frac{|\Omega|+|B_\rho(z)|}{|\Omega|}\right)^{2s/N}
=1+\frac{2s}{N|\Omega|}|B_\rho(z)|+O\bigl(|B_\rho(z)|^2\bigr).
\end{equation}
Combining \eqref{eq:eigenvaluescaling} and \eqref{eq:scalingfactor} with Theorem~\ref{prop:topological}, we obtain
\begin{align}
\mu_1(\widehat\Omega_\rho)
&=\left(\frac{|\Omega|+|B_\rho(z)|}{|\Omega|}\right)^{2s/N}\mu_1\bigl(\Omega\cup B_\rho(z)\bigr)\\
&=\left(1+\frac{2s}{N|\Omega|}|B_\rho(z)|+O\bigl(|B_\rho(z)|^2\bigr)\right)\\
&\quad\times\left(\mu_1(\Omega)+|B_\rho(z)|\,\inf_{\substack{u\in E_1(\Omega)\\\|u\|_{L^2(\Omega)}=1}}\mathcal D_z(u)+o\bigl(|B_\rho(z)|\bigr)\right)\\
&=\mu_1(\Omega)+|B_\rho(z)|\left(\inf_{\substack{u\in E_1(\Omega)\\\|u\|_{L^2(\Omega)}=1}}\mathcal D_z(u)+\frac{2s\mu_1(\Omega)}{N|\Omega|}\right) +o\bigl(|B_\rho(z)|\bigr)
\end{align}
as $\rho\to0$, with $z$ fixed.
By \eqref{eq:positivecoefficient}, we have $\mu_1(\widehat\Omega_\rho)>\mu_1(\Omega)$ for all sufficiently small $\rho>0$. That is, the shape optimization problem \eqref{eq:maximization} does not admit a maximizer.

\smallskip
Let us now prove that $\Theta_{s,m} <+ \infty$.
Let $D\subset\R^N$ be a ball of measure $am$, where $a \in (0,1)$.  
Fix any nontrivial $\phi\in \mathcal{C}_c^\infty(D)$ and extend it by zero to $\R^N$.
For any $\Omega$ admissible in \eqref{eq:maximization} and any $h\in\R^N$, set \[\phi_h(x):=\phi(x-h)\quad \text{and} \quad c_h:=m^{-1}\int_\Omega\phi_h.\]
Since $\phi_h$ is supported in $h+D$, the Cauchy--Schwarz inequality gives
$$
\int_\Omega(\phi_h-c_h)^2
=\int_\Omega\phi_h^2-\frac1m\left(\int_\Omega\phi_h\right)^2
\geq\left(1-\frac{|D|}{m}\right)\int_\Omega\phi_h^2
=(1-a)\int_\Omega\phi_h^2.
$$
Put 
\begin{equation}\label{eq:proofthem1:1}
g(x):=\int_{\R^N}\frac{|\phi(x)-\phi(y)|^2}{|x-y|^{N+2s}}\,dy,
\end{equation}
so that \[\int_{\R^N}g=[\phi]^2_{H^s(\R^N)}.\]
The function $\phi_h-c_h$ belongs to $H^s_{\Omega,0}$, has zero mean on $\Omega$, and has the same seminorm as $\phi_h$.
Thus, the variational characterization \eqref{eq:variational} and symmetry of the integrand give
\begin{equation}\label{eq:proof-bound1}
(1-a)\mu_1(\Omega)\int_\Omega\phi_h^2
\leq
\mu_1(\Omega)\int_\Omega(\phi_h-c_h)^2
\leq\frac{c_{N,s}}2[\phi_h]^2_{\Omega,0}
\leq c_{N,s}\int_\Omega g(x-h)\dx.
\end{equation}
By Tonelli's theorem and translation invariance, integrating \eqref{eq:proof-bound1} on $\R^N$ in the variable $h$ and using \eqref{eq:proofthem1:1}, we obtain 
$$
\mu_1(\Omega)\leq \frac{c_{N,s}[\phi]^2_{H^s(\R^N)}}{(1-a) \|\phi\|_{L^2(D)}^2}.
$$
Taking the infimum over all such $\phi$ and recalling the variational characterization \eqref{eq:variationaldirichlet} of the first Dirichlet eigenvalue $\lambda_1(D)$ of \eqref{eq:eigenvalueproblemdirichlet} on $D$, 
we conclude that 
\begin{equation}\label{eq:proofthem11:1} 
\Theta_{s,m}\leq \frac{2}{1-a} \lambda_1(D)
=
\frac{2}{a^{2s/N}(1-a)} \lambda_1(\Omega^*)
<\infty,
\end{equation}
where $\Omega^*$ is a ball of the volume $m$, and the equality takes place in view of the scaling identity $\lambda_1(D)=a^{-2s/N} \lambda_1(\Omega^*)$. 
By finding the maximum of $a \mapsto a^{2s/N}(1-a)$ in $(0,1)$ and substituting it into \eqref{eq:proofthem11:1}, we arrive at the desired inequalities \eqref{eq:thm11bound}. 
\qed

\section{Open questions and final remarks} \label{sec:openquestions}

Theorem \ref{thm:nonexistence} highlights an interesting contrast with the result in \cite{brascoparini} for the second eigenvalue of \eqref{eq:eigenvalueproblemdirichlet}: in the latter, the optimal configuration for the local case - the disjoint union of two equal balls - is, in a certain sense, attained in the limit; this does not occur for the Neumann problem \eqref{eq:eigenvalueproblem}, for which there always exist sets having a higher eigenvalue than the ball. 

We are left with several open problems. We will write $\mu_1^{(s)}(\Omega)$ (resp.\ $\lambda_1^{(s)}(\Omega)$) to indicate the dependence of the eigenvalue of \eqref{eq:eigenvalueproblem} (resp.\ \eqref{eq:eigenvalueproblemdirichlet}) on $s$.
\begin{itemize}
\item Although we proved that the supremum in the maximization problem
\begin{equation}\label{eq:finalsup}	
\sup\left\{\mu_1^{(s)}(\Omega) \,\Big|\,
\Omega\subset\R^N\text{ is a bounded Lipschitz open set},
|\Omega|=m
\right\} \end{equation}
is bounded, but not attained, we were not able to determine its exact value, nor to characterize the corresponding maximizing sequences. The contrast with the Dirichlet eigenvalue problem and the local case seems to indicate that this question might be particularly challenging. 
\item If $B$ is a ball of measure $m$, is it true that
\[ \lim_{s \to 1^-} \Theta_{s,m} = \mu_1^{\mathrm{loc}}(B)~?\]
\item 
As a consequence of Theorem \ref{thm:nonexistence} and the Faber--Krahn inequality \eqref{eq:FK}, we obtain that, for every bounded open set $\Omega \subset \R^N$ with Lipschitz boundary, it holds
\[	
\frac{\mu_1^{(s)}(\Omega)}{\lambda_1^{(s)}(\Omega)} < \frac{2(N+2s)^{1+2s/N}}{N(2s)^{2s/N}}.\]
This can be seen as a weak form of the P\'olya-type inequality 
\[ \frac{\mu_1^{\mathrm{loc}}(\Omega)}{\lambda_1^{\mathrm{loc}}(\Omega)} \leq \frac{\mu_1^{\mathrm{loc}}(\Omega^*)}{\lambda_1^{\mathrm{loc}}(\Omega^*)}<1,\] 
where $\lambda_1^{\mathrm{loc}}(\Omega)$ is the first eigenvalue of \eqref{eq:eigenvalueproblemdirichletlocal}, which follows from the Szego-Weinbereg inequality \eqref{eq:SW} and the Faber--Krahn inequality, cf.\ \cite{polya}. 
It is an open problem to determine the optimal constant $ \alpha(N,s)>0$, such that the inequality
\[ \frac{\mu_1^{(s)}(\Omega)}{\lambda_1^{(s)}(\Omega)} \leq \alpha(N,s). \]
holds true.
\end{itemize}

\medskip
\subsection*{AI usage declaration} 

The authors used Anthropic's Claude and OpenAI's ChatGPT to outline the strategy of the proofs and develop the arguments presented in this article. 
The authors critically reviewed the raw outputs and thoroughly revised them to make it accessible to the broad PDE research community. 
The authors take full responsibility for the content of the article, including the correctness of all results and proofs.

\end{document}